\documentclass[11pt]{article}
\usepackage{amsmath}
\usepackage{amssymb}
\usepackage{theorem}
\usepackage{euscript}
\usepackage{authblk}
\usepackage{verbatim}

\usepackage{ifthen}
\usepackage{xifthen}
\usepackage{xcolor}
\usepackage{fullpage}
\usepackage[english]{babel}
\usepackage{mathtools}
\usepackage{tikz}
\usepackage{float}
\usepackage{booktabs}
\usepackage{array}
\usepackage{longtable}
\usepackage[numbers,sort&compress]{natbib}
\usepackage{color}

\usepackage{hyperref}
\hypersetup
{
	colorlinks,
	citecolor=black,
	filecolor=black,
	linkcolor=black,
	urlcolor=black
}
\hypersetup{linktocpage} %-------------------------------------------------------------------------

\newtheorem{theorem}{Theorem}[section]
\newtheorem{lemma}[theorem]{Lemma}
\newtheorem{corollary}[theorem]{Corollary}
\numberwithin{equation}{section}

\newtheorem{definition}[theorem]{Definition}
\newtheorem{remark}{Remark}[section]
\numberwithin{equation}{section}
\def\ZZ{{\mathbb Z}}

\def\RRd{{\mathbb R}^d}

\def\NN{{\mathbb N}}
\def\RR{{\mathbb R}}

\def\TT{{\mathbb T}}

\def\RRd{{\mathbb R}^d}
\def\TTd{{\mathbb T}^d}

\def\Hh{{\mathcal H}}

\def\Jj{{\mathcal J}}

\def\Pp{{\mathcal P}}

\def\ZZ{{\mathbb Z}}
\def\NN{{\mathbb N}}
\def\RR{{\mathbb R}}

\def\EE{{\mathbb E}}
\def\TT{{\mathbb T}}

\def\RRd{{\mathbb R}^d}
\def\TTd{{\mathbb T}^d}

\def\supp{\operatorname{supp}}

\newcommand{\ba}{{\boldsymbol{a}}}

\newcommand{\bj}{{\boldsymbol{j}}}
\newcommand{\bk}{{\boldsymbol{k}}}

\newcommand{\bl}{{\boldsymbol{l}}}
\newcommand{\bm}{{\boldsymbol{m}}}
\newcommand{\bn}{{\boldsymbol{n}}}

\newcommand{\bs}{{\boldsymbol{s}}}

\newcommand{\bx}{{\boldsymbol{x}}}

\newcommand{\by}{{\boldsymbol{y}}}

\newcommand{\bz}{{\boldsymbol{z}}}

\newcommand{\bW}{{\boldsymbol{W}}}

\newcommand{\bone}{{\boldsymbol{1}}}

\newcommand{\bzero}{{\boldsymbol{0}}}
\newcommand{\rd}{{\rm d}}

\newcommand{\brac}[1]{\left(#1\right)}

\newcommand{\cD}{\mathcal D}
\newcommand{\cM}{\mathcal M}

\newcommand{\cB}{\mathcal B}
\newcommand{\cN}{\mathcal N}
\newcommand{\cK}{\mathcal K}
\newcommand{\cG}{\mathcal G}
\newcommand{\cS}{\mathcal S}
\newcommand{\cI}{\mathcal I}
\newcommand{\cR}{\mathcal R}
\newcommand{\new}[1]{{#1}}

\title{\sffamily {Optimal sampling recovery of functions with mixed smoothness}}

\author[a]{Dinh D\~ung}
\affil[a]{Information Technology Institute, Vietnam National University, Hanoi
	\protect\\
	144 Xuan Thuy, Cau Giay, Hanoi, Vietnam
	\protect\\
 dinhzung@gmail.com}

\date{\ttfamily December 28, 2026}
\begin{document}
\maketitle

\begin{abstract}
		
 We study the sampling widths $\varrho_n(\bW^r_p, L_p)$ of the class $\bW^r_p$ of periodic functions on the $d$-dimensional torus with mixed smoothness $r$, for $1 < p < \infty$. Recently, K\"a{\ss}emodel, Neumayer and Ullrich have constructed for $d = 2$ an explicit linear sampling algorithm based on sparse grids of piecewise constant interpolation corrected by digital nets, and proved the sharp order $\varrho_n(\bW^r_p, L_p) \asymp n^{-r}(\log n)^r$ for $\max\{1/p, 1/2\} < r < 1$. We prove the exact order
$$
 \varrho_n(\bW^r_p, L_p) \ \asymp \ n^{-r}(\log n)^{(d-1)r}
$$
 for all $d \ge 2$, $1 < p < \infty$ and $r > \max\{1/p, 1/2\}$. Our linear sampling algorithm attaining the exact order starts from the sparse grid quasi-interpolant by tensor product B-splines of an even order $\ell$, and corrects it by orthogonal projections onto periodic spline spaces, whose coefficients are computed by quasi-Monte Carlo rules on scaled digital nets. The corrections are organized by Whitney-type tiles and blocks in $d$ variables. For a fixed $\ell$, the algorithm is deterministic, explicit and universal for $\max\{1/p, 1/2\} < r < \ell$. The main new ingredients in the proof are a quadrature lemma for digital nets applied to piecewise polynomials, a Littlewood--Paley theorem for the tensor product orthogonal spline projections based on the unconditionality of periodic orthonormal spline systems, and, for the blocks, an inclusion--exclusion covering in $d$ variables together with a balanced choice of the net sizes.


\end{abstract}

\section{Introduction}
\label{Introduction}

Let $\TTd$, $d \ge 2$, be the $d$-dimensional torus, which we identify with $[0,1)^d$ equipped with the Lebesgue measure, and let $\bW^r_p$ be the unit ball of the periodic Sobolev space $W^r_p$ of functions with mixed smoothness $r$ in $L_p(\TTd)$ (see Section \ref{Preliminaries} for the definition). For a class $\bW$ of continuous functions on $\TTd$ and $1 \le p \le \infty$, the sampling widths are defined as
\begin{equation} \label{varrho_n}
 \varrho_n(\bW, L_p)
:= \
 \inf_{\by^1, \ldots, \by^n \in \TTd} \ \inf_{\psi_1, \ldots, \psi_n \in L_p(\TTd)} \ \sup_{f \in \bW} \Bigg\|f - \sum_{i=1}^n f(\by^i)\psi_i\Bigg\|_p .
\end{equation}
 The problem of finding the exact order of $\varrho_n(\bW^r_p, L_p)$ is one of the outstanding open problems in hyperbolic cross approximation and sampling recovery, see \cite[Open Problem 1.4]{DTU18B}. For $1 < p < \infty$ and $r > \max\{1/p, 1/2\}$, it is known that
\begin{equation} \label{known}
 n^{-r}(\log n)^{(d-1)r}
\ \lesssim \
 \varrho_n(\bW^r_p, L_p)
\ \lesssim \
 n^{-r}(\log n)^{(d-1)(r + 1/2)}.
\end{equation}
The upper bound is given by Smolyak's sparse grid algorithms \cite{Tem1993}, and the lower bound by the {Kolmogorov and the} linear widths, see {\cite[Theorems 4.3.1 and 4.5.1]{DTU18B}}.
Moreover, it was shown in \cite[Corollary 4.2]{Dung18} that
 for $1<p,q<\infty$ and $r>\max\{1/p,1/2\}$,
\begin{equation} \label{known-smolyak}
 	\varrho_n^{\operatorname{s}}(\bW^r_p,L_q)
	\ \asymp \
	\begin{cases}
 		n^{-r}(\log n)^{(d-1)(r+1/2)}
		& \text{if } p\ge q, \\
 		n^{-r+1/p-1/q}(\log n)^{(d-1)(r-1/p+1/q)}
		& \text{if } p<q.
	\end{cases}
\end{equation}

 Here $\varrho_n^{\operatorname{s}}(\bW,L_q)$ denotes
 the Smolyak sampling width, defined as in \eqref{varrho_n}
but with the infimum restricted to linear sampling
algorithms on Smolyak's sparse grids of cardinality
 at most $n$.
The asymptotic orders in \eqref{known-smolyak} are attained
by linear sampling algorithms on Smolyak's sparse grids
constructed via periodic B-spline quasi-interpolation
representations \cite[Corollary 4.2]{Dung18}.
In particular, taking $q=p$, we conclude that the upper
bound in \eqref{known} cannot be improved in order by
linear sampling  algorithms based solely on
Smolyak's sparse grids.

For $p=2$, Dolbeault, Krieg and Ullrich \cite{DKU2023}
established, by a nonconstructive argument, that the
lower bound in \eqref{known} is asymptotically sharp.
A constructive proof yielding an implementable randomized
sampling algorithm was recently given in \cite{CDKU2026}.
Both results rely on least squares approximation at
randomly chosen sampling points and exploit the Hilbert
space structure of $L_2$.
For recent progress in the non-Hilbertian setting,
specifically in the case $p>2$, we refer to \cite{Dung26LS}.

 Recently, K\"a{\ss}emodel, Neumayer and Ullrich \cite{KNU26} have found a new approach to this problem in two variables. They start from the sparse grid interpolant by piecewise constant functions and correct it by the Haar components of the interpolation error on the hyperbolic cross. {Since these Haar coefficients are integrals, they compute them approximately by quasi-Monte Carlo rules on scaled Hammersley point sets.} The resulting explicit linear sampling algorithm uses $O(2^mm)$ function values, and gives the error $O(2^{-rm})$ on $\bW^r_p$ in $L_p$ for all $1 < p < \infty$ and $\max\{1/p, 1/2\} < r < 1$. Hence, they proved that for $d = 2$,
\begin{equation} \label{KNU}
 \varrho_n(\bW^r_p, L_p)
\ \asymp \
 n^{-r}(\log n)^{r}, \quad 1 < p < \infty, \ \max\{1/p, 1/2\} < r < 1.
\end{equation}
The restriction $r < 1$ comes from the Haar system and the piecewise constant interpolation. Their proof is based on three ingredients: a sampling representation with a Littlewood--Paley-type norm equivalence, a multiscale decomposition in which the error is measured, and quadrature rules which are exact on the resolved sampling pieces. The interplay of the first two ingredients is organized by a combinatorial construction of Whitney-type tiles and blocks in two variables. {In their paper, the quadrature lemma for piecewise constant functions on Hammersley sets, the Littlewood--Paley estimates for families of Haar projections and for the near pairs, the tiles, blocks and their parameters, and the scheme of the error analysis are given for $d = 2$; extensions to higher smoothness and to $d \ge 3$ are proposed in their Remarks 24 and 25 (for $d \ge 3$, with blocks of tiles and free coordinates, signs of the inclusion--exclusion principle and digital $(t,n,d)$-nets, together with a numerical check of the covering for $d = 3$), and at the end of their Section 4.1, the multiplicity of a block in $d$ variables is suggested to be the product of all its tile lengths except the largest one; but the optimal order for $d \ge 3$ is not proved. In the present paper, these steps are carried out for B-splines of arbitrary even order and in $d$ variables, with a different choice of the multiplicities (Subsection~\ref{subsec:counting}).}

The exact order \eqref{KNU} for $d = 2$ and $\max\{1/p,1/2\} < r < 1$ was proved in version~1 of \cite{KNU26} (arXiv:2612.04302v1, 2 Dec 2026). The exact order for all $d \ge 2$ and all $r > \max\{1/p,1/2\}$ was first proved in version~1 of the present paper (arXiv:2612.06814v1, 4 Dec 2026), by B-spline quasi-interpolation and orthogonal spline projections.  A different proof, by blending trigonometric Smolyak interpolation with the Haar correction, was given later in version~2 of \cite{KNU26} (9 Dec 2026) for $d = 2$ and all $r > \max\{1/p,1/2\}$, and outlined there for $d \ge 3$. The description of \cite{KNU26} above refers to its version~1.
%Extensions to higher smoothness and to $d > 2$ are discussed in Remarks 24 and 25 of their paper, where the optimal order for $d \ge 3$ is expected but not proved.

 The purpose of the present paper is to extend \eqref{KNU} to all $d \ge 2$ and all $r > \max\{1/p, 1/2\}$. Let us briefly describe the main contributions of our paper. We replace the piecewise constant sampling representation by the periodic B-spline quasi-interpolation sampling representation of an even order $\ell$, for which the direct Littlewood--Paley-type inequality (Lemma \ref{lemma:Dung18} below) has been proved in \cite{Dung18} for $\max\{1/p, 1/2\} < r < \ell$ (see \cite{Dung11} for B-spline quasi-interpolant representations of functions with mixed smoothness on the cube), and the Haar system by the orthogonal projections onto the periodic spline spaces of the same order. Moreover, we develop a combinatorial construction of tiles and blocks in $d$ variables. Our main result is the following theorem.

\begin{theorem} \label{thm:main}
 Let $d \ge 2$ and let $\ell \in \NN$ be even. For every $m \in \NN_0$, there are an explicitly constructed deterministic set
$$
 X_m \ = \ \{\by^1, \ldots, \by^{n_m}\} \ \subset \ \TTd, \qquad n_m \ \le \ C(m + 1)^{d-1}2^m,
$$
 and explicitly constructed deterministic functions $\psi_1, \ldots, \psi_{n_m}$, all depending only on $m$, $d$ and $\ell$, such that the linear sampling algorithm
\begin{equation} \label{A_m-form}
 A_mf \ := \ \sum_{i=1}^{n_m}f(\by^i)\,\psi_i, \qquad f \in C(\TTd),
\end{equation}
satisfies the following. For all $1 < p < \infty$, $\max\{1/p, 1/2\} < r < \ell$ and $f \in W^r_p$,
\begin{equation} \label{main}
 \|f - A_mf\|_p \ \le \ C_{p,r}\,2^{-rm}\|f\|_{W^r_p} .
\end{equation}
 Moreover, the functions $\psi_i$ are linear combinations of tensor product periodic B-splines of order $\ell$. The nodes are contained in the full grid of mesh size $h_m := \ell^{-1}2^{-m}$, i.e., $X_m \subset h_m\mathbb Z^d \cap [0,1)^d$, which means that every node has coordinates which are integer multiples of $h_m$.
 Here, the constant $C$ depends only on $d$, $\ell$ and the fixed quasi-interpolation operator and nets of Sections \ref{Preliminaries} and \ref{sec:quad}, and the constant $C_{p,r}$ depends in addition on $p$ and $r$.
\end{theorem}

Since every $r > \max\{1/p, 1/2\}$ satisfies $r < \ell$ for a sufficiently large even $\ell$, from Theorem~\ref{thm:main} and the lower bound in \eqref{known} we obtain the following result. It answers \cite[Open Problem 1.4]{DTU18B} (see also \cite[Open Problem 5.1]{DTU18B}) for $1 < p < \infty$ and $r > \max\{1/p, 1/2\}$. The cases $p = 1$ and $p = \infty$, and the case of small smoothness $1/p < r \le 1/2$, $2 < p < \infty$ (see \cite[Open Problem 5.4]{DTU18B}), remain open.

\begin{corollary} \label{cor:main}
 Let $d \ge 2$, $1 < p < \infty$ and $r > \max\{1/p, 1/2\}$. Then for $n \ge 2$, we have
$$
 \varrho_n(\bW^r_p, L_p)
\ \asymp \
 n^{-r}(\log n)^{(d-1)r}.
$$
 For sufficiently large $n$, this order is attained by $A_m$ with an even $\ell>r$ and the largest $m$ satisfying $C(m+1)^{d-1}2^m\le n$, where $C$ is the constant in Theorem \ref{thm:main}.
\end{corollary}

 For a fixed $\ell$, the nodes $\by^i$ and the functions $\psi_i$ do not depend on $p$ and $r$, i.e., the algorithms $A_m$ are universal for all $1 < p < \infty$ and $\max\{1/p, 1/2\} < r < \ell$. Even for $\ell=2$, it covers the entire
 range $\max\{1/p,1/2\}<r<2$; if moreover $\vartheta(0)=1$ and $\vartheta(j)=0$ for $j\ne0$, then $Q_k$ is piecewise linear interpolation, and our algorithm is associated with the tensor-product classical periodic Faber--Schauder basis. The set $X_m$ and the operator $A_m$ are given explicitly in Section \ref{sec:algorithm}, and the representation \eqref{A_m-form} is proved in Theorem \ref{thm:nodes}. We do not discuss the number of arithmetic operations needed to compute $A_mf$.

 Let us briefly describe the structure of the proof of Theorem \ref{thm:main}. We start from the periodic B-spline quasi-interpolation representation of $f$ and from the sparse grid quasi-interpolant, which uses the values of $f$ on Smolyak's sparse grid. The error of the sparse grid quasi-interpolant is larger than the optimal one by a logarithmic factor, and this loss comes from the components of the error on the hyperbolic cross. Therefore, we decompose the error by the orthogonal projections onto the spline spaces, into pieces indexed by pairs of a projection level and a sampling level. These pairs are split into near pairs and far pairs. The part of the near pairs already has the optimal order and is not computed. The part of the far pairs is covered by blocks of levels with signs. For each block, it is the orthogonal projection of a filtered function onto a spline space, whose coefficients are integrals. We approximate these integrals by quasi-Monte Carlo rules on scaled digital nets, whose sizes are chosen individually for the blocks. The values of the filtered function at the net points are computed from the values of $f$ on the sparse grid and on a small number of additional points. The algorithm $A_m$ is  Smolyak's sparse grid B-spline quasi-interpolant plus these discretized projections. Its error consists of the part of the near pairs and of the quadrature errors. We estimate the quadrature errors pointwise by maximal functions, and sum them over the blocks by a Littlewood--Paley theorem for the orthogonal spline projections.

Let us explain the main difficulties. Two steps of the approach for $d = 2$ and $r < 1$ described above do not carry over to B-splines of even order $\ell \ge 2$. The first one is the exactness of the quasi-Monte Carlo rules on the resolved sampling pieces: products of splines are piecewise polynomials, not piecewise constant functions, and are not integrated exactly. Our main new analytic ingredient is a quadrature lemma (Lemma \ref{lemma:quad}) which gives the error bound $(k + 1)^{d-1}2^{-k}$ for scaled digital nets applied to piecewise polynomials, where $k$ is the number of extra binary digits, and its local form for the discretized spline projections (Theorem \ref{thm:Etilde}). The second one is the nestedness of the interpolation operators used in the filters. B-spline quasi-interpolation operators are not nested, and we define the filters directly by telescoping of the quasi-interpolation representation. Moreover, the orthogonal spline projections have no explicit Littlewood--Paley theory as the Haar system. We prove it (Theorem \ref{thm:LP}) by using the unconditionality of periodic orthonormal spline systems in $L_p(\TT)$ proven by Keryan and Passenbrunner \cite{KP19}, the Khintchine inequality for products of independent random signs and a tensor product argument.

 The combinatorial construction in $d$ variables requires three new points. First, the tile constant $3$, which suffices for $d = 2$, has to be replaced by a constant $\kappa > d$; we show that $\kappa > d$ is necessary for the near-pair estimate, and we take $\kappa := 2d - 1$, for which the near-pair factor is $2d$. Second, the far pairs are covered by strips with one free coordinate and by full blocks indexed by the sets $S$ of at least two coordinates, with the signs of the inclusion--exclusion principle. Third, { a single complexity parameter for each block determines its multiplicity bound and over-resolution,} so that the number of nodes is of order $(m + 1)^{d-1}2^m$ and the error of order $2^{-rm}$. Finally, the new error terms coming from the resolved pieces are still summable with the same choice of the over-resolutions.

Let us compare the present approach with the blending approach of version~2 of \cite{KNU26}. The blending algorithm is universal for all $r > \max\{1/p,1/2\}$, without an upper bound on $r$ given by the order of a spline system, while its approximants contain a Haar part and are discontinuous. The approximants $A_mf$ of the present paper are linear combinations of tensor product B-splines of order $\ell$, and hence belong to $C^{\ell-2}(\TTd)$. In $d$ variables, we extend the construction of version~1 of \cite{KNU26} along the lines proposed in its Remark 25, with the tile constant $\kappa = 2d - 1$ and the inclusion--exclusion covering by strips and full blocks, while version~2 of \cite{KNU26} uses a different construction: tiles with the separation $d + 1$ and a partition of the far pairs by the coordinate of the largest tile.

 The paper is organized as follows. In Section \ref{Preliminaries}, we fix the notation and collect the facts on the Sobolev spaces $W^r_p$, the B-spline quasi-interpolation representation and the orthogonal spline projections which we use. In Section \ref{sec:quad}, we construct the nets, and prove the quadrature lemma and an error bound for the discretized spline projections. In Section \ref{sec:Lp}, we prove a Littlewood--Paley theorem for the tensor product orthogonal spline projections in $L_p(\TTd)$ and its consequences. In Section \ref{sec:algorithm}, we define the tiles, the near and far pairs and the blocks in $d$ variables, the filters and the algorithm $A_m$, and count its nodes. In Section \ref{sec:proof}, we prove Theorem \ref{thm:main} and Corollary \ref{cor:main}. Section \ref{sec:remarks} contains some concluding remarks. The proofs of the combinatorial lemmas of Section \ref{sec:algorithm} are given in Appendix \ref{sec:appendix}, and a list of notation is given in Appendix \ref{sec:notation}.

 The main notation is collected in Table \ref{table:notation} in Appendix \ref{sec:notation}. We use the following convention for multi-indices of levels in $\NN_0^d$: $\bk$ is always a sampling level (the index of the piece $q_\bk(f)$ of the B-spline quasi-interpolation representation of $f$), $\bn$ is always a projection level (the index of the orthogonal spline projection $\Delta_\bn$), and $\bm$ is the shape of a spline space $V_\bm$ onto which we project.

\section{Preliminaries}
\label{Preliminaries}

In this section, we fix the notation and collect the facts which we use: the Sobolev spaces $W^r_p$, the B-spline quasi-interpolation sampling representation and its Littlewood--Paley-type inequality, the orthogonal projections onto the periodic spline spaces and the decay of the inverses of their Gram matrices, and a vector-valued maximal inequality.

 We use the following notation: $\NN_0 := \{0, 1, 2, \ldots\}$; $[d] := \{1, \ldots, d\}$; $|\bx|_1 := \sum_{i=1}^d|x_i|$ for $\bx \in \RRd$; $\bx \le \bx'$ means $x_i \le x'_i$, $i \in [d]$; $\#Y$ denotes the cardinality of a finite set $Y$, and $|\Omega|$ the Lebesgue measure of a measurable set $\Omega$. For a measurable set $\Omega \subset \RRd$ and an integrable function $g$ on $\Omega$, we use the abbreviation $\int_\Omega g := \int_\Omega g(\bx)\,\rd\bx$; for instance, {$\int_B|g|^\sigma = \int_B|g(\bx)|^\sigma\,\rd\bx$}. As a rule, $\bx$ denotes a point of $\TTd$ or $\RRd$, $\bz$ a variable of integration, and $\by$ a node, i.e., a point of a finite point set at which functions are evaluated. All functions are real-valued (the complex case follows by considering the real and imaginary parts). Distances on $\TT = [0,1)$ are taken modulo $1$, and functions on $\TTd$ are extended periodically to $\RRd$. We denote by $C$ a constant depending only on $d$, $\ell$ and the fixed quasi-interpolation operator and nets below, and by $C_p$, $C_{p,r}$ constants depending in addition on $p$ and $r$, which may be different at different places; $A \lesssim B$ means $A \le CB$ for some positive constant $C$, and $A \asymp B$ means $A \lesssim B$ and $B \lesssim A$.

\noindent
{\it Sobolev spaces of mixed smoothness.} We define the univariate Bernoulli kernel
$$
F_r(x) := 1 + 2\sum_{k=1}^\infty k^{-r}\cos(2\pi kx - r\pi/2), \quad x \in \TT,
$$
and the multivariate Bernoulli kernel
$$
F_r(\bx) := \prod_{i=1}^dF_r(x_i),
\quad
\bx \in \TTd.
$$
 For $r > 0$ and $1 \le p \le \infty$, the Sobolev space $W^r_p$ of mixed smoothness $r$ is defined by
$$
W^r_p := \bigg\{f = F_r * \varphi := \int_{\TTd}F_r(\cdot - \bz)\varphi(\bz)\,\rd\bz: \ \varphi \in L_p(\TTd)\bigg\},
$$
with the norm $\|f\|_{W^r_p} := \|\varphi\|_p$, and $\bW^r_p$ is its unit ball, see \cite[Section 3.1]{Dung18} and \cite[Section 3.1]{DTU18B}. If $r > 1/p$, then every $f \in W^r_p$ can be identified with a continuous function on $\TTd$.

\noindent
{\it Periodic B-splines.} Fix an even number $\ell \in \NN$. Let $M$ be the cardinal B-spline of order $\ell$ with support $[0, \ell]$ and knots at the points $0, 1, \ldots, \ell$. For $k \in \NN_0$, put $h_k := \ell^{-1}2^{-k}$ and $L_k := \ell2^k$. We call the intervals $[sh_k, (s + 1)h_k)$, $0 \le s < L_k$, the cells of level $k$ in $\TT$. For $0 \le s < L_k$, we define the periodic B-spline $N_{k,s}$ as the periodization of a scaled translate of $M$:
$$
N_{k,s}(x) := \sum_{l \in \ZZ}M\big(x/h_k - s + lL_k\big), \quad x \in \RR.
$$
Then $N_{k,s}$ is $1$-periodic, $0 \le N_{k,s} \le 1$, and in $\TT$ the support of $N_{k,s}$ consists of the $\ell$ cyclically consecutive cells of level $k$ with indices $s, s + 1, \ldots, s + \ell - 1$ modulo $L_k$. Up to notation, this is the B-spline system of \cite[Section 2.1]{Dung18}. Denote by $V_k$ the span of the $N_{k,s}$, $0 \le s < L_k$. It is the space of $1$-periodic splines of order $\ell$ with the knots $sh_k$, $s \in \ZZ$, and $\dim V_k = L_k$. Since the knots of level $k - 1$ are knots of level $k$, we have $V_{k-1} \subset V_k$.

For $\bk \in \NN_0^d$, put
$$
\cI(\bk) \ := \ \{\bs \in \NN_0^d: \ s_i < L_{k_i}, \ i \in [d]\}.
$$
For $\bs \in \cI(\bk)$, we define the tensor product B-splines and their span by
$$
N_{\bk,\bs}(\bx) \ := \ \prod_{i=1}^dN_{k_i,s_i}(x_i),
\qquad
V_\bk \ := \ V_{k_1} \otimes \cdots \otimes V_{k_d}.
$$
 We denote by $\cD_\bk$ the set of boxes $D = D_1 \times \cdots \times D_d$, where $D_i$ is a cell of level $k_i$, and call them the cells of shape $\bk$. We have
$$
|D| \ = \ \prod_{i=1}^dh_{k_i} \ = \ \ell^{-d}2^{-|\bk|_1}, \quad D \in \cD_\bk.
$$
On every cell $D \in \cD_\bk$, a function $g \in V_\bk$ coincides with a polynomial of degree at most $\ell - 1$ in each variable. If $\bm \le \bk$, then $V_\bm \subset V_\bk$, and every cell of shape $\bk$ is contained in a cell of shape $\bm$.

For a function $g \in V_\bk$, we have the Nikol'skii inequality
\begin{equation} \label{Nikolskii}
\|g\|_\infty \ \le \ C\,2^{|\bk|_1/p}\|g\|_p, \quad 1 \le p < \infty .
\end{equation}
{Indeed, let $\bx \in D \in \cD_\bk$. On $D$, the function $g$ is a polynomial of degree at most $\ell - 1$ in each variable. Mapping $D$ affinely onto $[0,1]^d$ and using the equivalence of norms on this finite-dimensional space of polynomials, we get $|g(\bx)| \le C|D|^{-1/p}\|g\|_{L_p(D)} \le C\ell^{d/p}2^{|\bk|_1/p}\|g\|_p$, with $C$ depending only on $d$, $\ell$ and $p$.}

\noindent
{\it B-spline quasi-interpolation sampling representation.} We use the B-spline quasi-interpolation operators of \cite[Section 2.1]{Dung18}. Let $\mu_0 \ge \tfrac{\ell}{2} -1$ and  $\vartheta = (\vartheta(j))_{|j| \le \mu_0}$ be a finite even sequence such that the operator
$$
Q(f, x) := \sum_{s \in \ZZ}\Bigg(\sum_{j = -\mu_0}^{\mu_0}\vartheta(j)f(s - j + \ell/2)\Bigg)M(x - s)
$$
reproduces the polynomials of degree at most $\ell - 1$.  We fix such a sequence $\vartheta$ once and for all for a given  $\ell$. For $k \in \NN_0$, the periodic quasi-interpolation operator $Q_k$ is defined for functions $f$ on $\TT$ by
\begin{equation} \label{Q_k}
Q_kf(x) := \sum_{s=0}^{L_k - 1}a_{k,s}(f)N_{k,s}(x),
\qquad
a_{k,s}(f) := \sum_{j = -\mu_0}^{\mu_0}\vartheta(j)f\big(h_k(s - j + \ell/2)\big),
\end{equation}
see \cite[(7) and (15)]{Dung18}. Since $\ell$ is even, the function values in \eqref{Q_k} are taken on the grid $h_k\ZZ$ (modulo $1$). For every $x \in \TT$, we have $N_{k,s}(x) \not= 0$ for at most $\ell$ indices $s$. Hence,
\begin{equation} \label{locality}
 \text{$Q_kf(x)$ is a linear combination of at most $J_0 := \ell(2\mu_0 + 1)$ values of $f$ on $h_k\ZZ$.}
\end{equation}
Moreover, $\|Q_kf\|_\infty \le C\|f\|_\infty$, and $Q_kf \to f$ uniformly as $k \to \infty$ for every $f \in C(\TT)$, see \cite[(10) and (16)]{Dung18}. We put $Q_{-1} := 0$ and $Q_\infty := {\rm Id}$, and for $\bk \in (\NN_0 \cup \{-1, \infty\})^d$, we define
$$
Q_\bk \ := \ Q_{k_1} \otimes \cdots \otimes Q_{k_d},
$$
where the univariate operator $Q_{k_i}$ is applied to the function $f$ by considering $f$ as a function of variable $x_i$ with the other variables held fixed. For $\bk \in \NN_0^d$, we define the operators
$$
q_\bk := \bigotimes_{i=1}^d(Q_{k_i} - Q_{k_i - 1}).
$$
Then $q_\bk(f) \in V_\bk$, since $V_{k-1} \subset V_k$. By \cite[Lemma 2.1]{Dung18}, every continuous function $f$ on $\TTd$ is represented by the B-spline series
\begin{equation} \label{representation}
f \ = \ \sum_{\bk \in \NN_0^d}q_\bk(f)
\end{equation}
converging in $C(\TTd)$ in the sense that the rectangular partial sums
$$
\sum_{\bk' \in \NN_0^d,\ \bk' \le \bk}q_{\bk'}(f) \ = \ Q_{\bk} f
$$
 converge to $f$ uniformly as $\min_{1\le i \le d} k_i \to \infty$. The following direct Littlewood--Paley-type inequality has been proved in \cite[Theorem 3.1]{Dung18}{  for the same periodic B-splines $N_{k,s}$ of even order $\ell$, the same mesh sizes $h_k = \ell^{-1}2^{-k}$, the same quasi-interpolation operators $Q_k$ and the same range of $p$ and $r$}.

\begin{lemma} \label{lemma:Dung18}
Let $1 < p < \infty$ and $\max\{1/p, 1/2\} < r < \ell$. Then for every $f \in W^r_p$, we have
$$
\|f\|_{p,r} := \Bigg\|\Bigg(\sum_{\bk \in \NN_0^d}\big|2^{r|\bk|_1}q_\bk(f)\big|^2\Bigg)^{1/2}\Bigg\|_p
\ \le \ C_{p,r}\|f\|_{W^r_p}.
$$
\end{lemma}

By Lemma \ref{lemma:Dung18} and \eqref{Nikolskii}, for $f \in W^r_p$ with $1 < p < \infty$ and $\max\{1/p, 1/2\} < r < \ell$, we have
\begin{equation} \label{q_k-sup}
\|q_\bk(f)\|_\infty \ \le \ C\,2^{|\bk|_1/p}\|q_\bk(f)\|_p \ \le \ C_{p,r}\,2^{-(r - 1/p)|\bk|_1}\|f\|_{W^r_p}, \quad \bk \in \NN_0^d,
\end{equation}
and consequently, the series \eqref{representation} converges absolutely and uniformly, since $r > 1/p$ and
$$
\#\{\bk \in \NN_0^d: \ |\bk|_1 = n\} \ = \ \binom{n + d - 1}{d - 1} \ \le \ (n + 1)^{d-1}, \quad n \in \NN_0.
$$

\noindent
{\it Orthogonal spline projections.} For $k \in \NN_0$, let $E_k$ be the orthogonal projection of $L_2(\TT)$ onto $V_k$, and put $E_{-1} := 0$ and $\Delta_k := E_k - E_{k-1}$. For $\bm, \bn \in \NN_0^d$, let
$$
E_\bm \ := \ \bigotimes_{i=1}^dE_{m_i},
\qquad
\Delta_\bn \ := \ \bigotimes_{i=1}^d\Delta_{n_i}.
$$
Since $V_{k-1} \subset V_k$, the operators $\Delta_\bn$, $\bn \in \NN_0^d$, are mutually orthogonal projections, and
$$
\sum_{\bn \in \NN_0^d,\ \bn \le \bm}\Delta_\bn \ = \ E_\bm,
\qquad
\Delta_\bn E_\bm \ = \ \Delta_\bn \quad \text{for} \quad \bn \le \bm .
$$
Moreover, if $g \in V_\bk$ and $\bn \not\le \bk$, then $\Delta_\bn g = 0$, since $\Delta_{n_i}$ annihilates $V_{k_i} \subset V_{n_i - 1}$ in the variable $x_i$ if $n_i > k_i$. For a finite set $\cN \subset \NN_0^d$, we put $$\Delta_\cN := \sum_{\bn \in \cN}\Delta_\bn.$$

The projection $E_\bm$ is given by
\begin{equation} \label{E_m}
E_\bm g \ = \ \sum_{\bs \in \cI(\bm)}\big(G_\bm^{-1}b(g)\big)_\bs N_{\bm,\bs},
\qquad
b_\bs(g) := \int_{\TTd}g(\bx)N_{\bm,\bs}(\bx)\,\rd\bx,
\end{equation}
where
$$
G_\bm \ := \ \big(\langle N_{\bm,\bs}, N_{\bm,\bs'}\rangle\big)_{\bs,\bs' \in \cI(\bm)}
$$
is the Gram matrix of the B-splines of shape $\bm$. We need the exponential decay of the entries of $G_\bm^{-1}$. In one variable, let
$$
\xi(j) \ := \ \int_\RR M(t)M(t - j)\,\rd t, \quad j \in \ZZ.
$$
Unfolding the periodic integral, we have for all $k \in \NN_0$,
$$
\langle N_{k,s}, N_{k,s'}\rangle \ = \ h_k\sum_{l \in \ZZ}\xi(s - s' + lL_k).
$$
Since $\xi(j) = 0$ for $|j| \ge \ell$, at most one term of this sum is nonzero if $L_k \ge 2\ell$, while for $L_k = \ell$, i.e., $k = 0$, several terms may be nonzero. The matrix
$$
\Xi_k := \Bigg(\sum_{l \in \ZZ}\xi(s - s' + lL_k)\Bigg)_{s,s' = 0}^{L_k - 1}
$$
is circulant, and its eigenvalues are the values of the trigonometric polynomial
$$
\hat\xi(x) \ := \ \sum_{j \in \ZZ,\ |j| < \ell}\xi(j)e^{ijx}
$$
at the points $x = 2\pi j/L_k$, $0 \le j < L_k$. Since the integer translates of $M$ form a Riesz basis of their span, $\hat\xi$ is positive on $\RR$, see \cite[Chapter 4]{Chui92}. Let
$$
\varpi(j) := \frac{1}{2\pi}\int_0^{2\pi}\frac{e^{-ijx}}{\hat\xi(x)}\,\rd x, \quad j \in \ZZ,
$$
be the Fourier coefficients of $1/\hat\xi$. Since $\hat\xi$ has no zeros in a strip $|{\rm Im}\,x| \le c_0$ for some $c_0 > 0$, shifting the contour of integration gives $|\varpi(j)| \le C\rho_0^{|j|}$ with $\rho_0 := e^{-c_0} < 1$. The inverse of the circulant matrix $\Xi_k$ is the circulant matrix with the entries
$$
(\Xi_k^{-1})_{s,s'} \ = \ \sum_{l \in \ZZ}\varpi(s - s' + lL_k),
$$
and hence,
\begin{equation} \label{Gamma-inverse}
|(\Xi_k^{-1})_{s,s'}| \ \le \ \frac{2C\rho_0^{|s - s'|_{\rm per}}}{1 - \rho_0^{L_k}} \ \le \ C\rho_0^{|s - s'|_{\rm per}},
\end{equation}
where $|s - s'|_{\rm per}$ is the distance of $s - s'$ to $L_k\ZZ$, and $C$ and $\rho_0$ depend only on $\ell$ ({for the exponential decay of the inverse Gram matrix of B-splines, see Domsta \cite{Dom72}, and for periodic B-splines, \cite{Dom76}; }for the nonperiodic analog of \eqref{Gamma-inverse}, see \cite{DMS84}). Since
$$
G_\bm \ = \ \Bigg(\prod_{i=1}^dh_{m_i}\Bigg)\Xi_{m_1} \otimes \cdots \otimes \Xi_{m_d}
$$
and $|D| = h_{m_1}\cdots h_{m_d}$ for $D \in \cD_\bm$, we obtain the exponential decay of the entries of $G_\bm^{-1}$
\begin{equation} \label{Gram-inverse}
|(G_\bm^{-1})_{\bs,\bs'}| \ \le \ C|D|^{-1}\rho_0^{\sum_{i=1}^d|s_i - s'_i|_{\rm per}} .
\end{equation}

\noindent
{\it Maximal functions.} For a locally integrable function $g$ on $\TTd$, we define the maximal function
$$
\cM g(\bx) := \sup_{\cR \ni \bx}\frac{1}{|\cR|}\int_\cR|g(\bz)|\,\rd\bz,
$$
where the supremum is taken over all boxes $\cR = R_1 \times \cdots \times R_d \subset \RRd$ containing $\bx$ with intervals $R_i$ of length at most $1$. For $i \in [d]$, denote by $\cM_i$ the univariate Hardy--Littlewood maximal function in the variable $x_i$ with the other variables held fixed. Then
\begin{equation} \label{cM g le}
	\cM g \le \cM_1(\cM_2(\cdots\cM_d(g)\cdots)),
\end{equation}
 by iterated averaging over $R_d, R_{d-1}, \ldots, R_1$ (for the mixed maximal functions, see also \cite[Section 3.2]{Dung18}). The following lemma is a consequence of the Fefferman--Stein inequality \cite{FS71}, applied in each variable.

\begin{lemma} \label{lemma:FS}
Let $1 < p < \infty$ and $1 \le \sigma < \min\{p, 2\}$. Then for every sequence $(g_\bk)_{\bk \in \NN_0^d}$ of measurable functions on $\TTd$, we have (with the maximal functions taking values in $[0, \infty]$)
$$
\Bigg\|\Bigg(\sum_{\bk \in \NN_0^d}\big(\cM|g_\bk|^\sigma\big)^{2/\sigma}\Bigg)^{1/2}\Bigg\|_p
\ \le \ C_{p,\sigma}\Bigg\|\Bigg(\sum_{\bk \in \NN_0^d}|g_\bk|^2\Bigg)^{1/2}\Bigg\|_p .
$$
\end{lemma}

\begin{proof}
Put $w_\bk := |g_\bk|^\sigma$, $\tilde p := p/\sigma > 1$ and $\tilde q := 2/\sigma > 1$. The left-hand side is equal to
$$
\Bigg\|\Bigg(\sum_{\bk \in \NN_0^d}(\cM w_\bk)^{\tilde q}\Bigg)^{1/\tilde q}\Bigg\|_{\tilde p}^{1/\sigma}.
$$
Because of \eqref{cM g le}, the Fefferman--Stein inequality in $L_{\tilde p}(\ell_{\tilde q})$, applied successively for $\cM_1, \ldots, \cM_d$ for almost every fixed value of the other variables, gives the bound
$$
C\Bigg\|\Bigg(\sum_{\bk \in \NN_0^d}w_\bk^{\tilde q}\Bigg)^{1/\tilde q}\Bigg\|_{\tilde p}^{1/\sigma},
$$
which is the right-hand side. The sums over finite sets of indices are bounded uniformly, and the claim follows by monotone convergence.
\hfill
\end{proof}

\section{A quadrature lemma and discretized spline projections}
\label{sec:quad}

In this section, we construct the nets, and prove the quadrature lemma for scaled nets applied to piecewise polynomials and its local form for the discretized spline projections.

\subsection{Nets and discrepancy}

In this subsection, we construct the point sets of the quasi-Monte Carlo rules and estimate their discrepancy.

We first recall some notions from the theory of digital nets, see \cite[Chapter 4]{Nie92} and \cite{DP10}. For $\bj \in \NN_0^d$, an elementary box of shape $\bj$ in $[0,1)^d$ is a box
$$
 B \ = \ \prod_{i=1}^d\big[s_i2^{-j_i}, (s_i + 1)2^{-j_i}\big), \quad s_i \in \ZZ, \ 0 \le s_i < 2^{j_i},
$$
of volume $|B| = 2^{-|\bj|_1}$. It is a product of dyadic intervals of lengths $2^{-j_1}, \ldots, 2^{-j_d}$ (in \cite{Nie92}, an elementary interval in base $2$). Denote by $\cB_\bj$ the set of all elementary boxes of shape $\bj$. For every $\bj$, the $2^{|\bj|_1}$ boxes of $\cB_\bj$ form a partition of $[0,1)^d$.  The elementary boxes of a fixed volume $2^{-k}$ have all the shapes $\bj$ with $|\bj|_1 = k$, from thin vertical to thin horizontal ones. This is the reason why they fit the hyperbolic cross. Moreover, they correspond to the spline cells: if $\bm \le \bk$ and $D$ is a cell of shape $\bm$, then the affine map of $[0,1)^d$ onto $D$ maps the elementary boxes of shape $\bk - \bm$ onto the cells of shape $\bk$ contained in $D$.

For integers $0 \le t \le n$, a $(t,n,d)$-net in base $2$
is a collection of $2^n$ points in $[0,1)^d$ such that
every elementary box of volume $2^{t-n}$ contains exactly
$2^t$ of them, counted with multiplicity. Thus a
$(t,n,d)$-net is equidistributed with respect to all
elementary boxes of volume $2^{t-n}$, regardless of their
shape; the smaller $t$, the better the equidistribution.
For $d=2$ and $t=0$, the Hammersley point set with $2^n$
points is a $(0,n,2)$-net: every elementary box of area
$2^{-n}$ contains exactly one of its points.

For $d' \in \NN$, $\bx \in [0,1)^{d'}$ and
$n \in \NN_0$, we denote by
$$
[\bx]_n \ := \ \big(2^{-n}\lfloor2^nx_1\rfloor,
\ldots, 2^{-n}\lfloor2^nx_{d'}\rfloor\big)
$$
the point obtained by truncating the binary expansion
(chosen to be terminating at dyadic rationals) of every
coordinate of $\bx$ after $n$ digits. Since an elementary
box of volume at least $2^{-n}$ has all side lengths at
least $2^{-n}$, a point $\bx$ belongs to such a box if
and only if $[\bx]_n$ does.

For $t \in \NN_0$, a sequence $(\by_j)_{j \in \NN_0}$
in $[0,1)^{d'}$ is called a $(t,d')$-sequence in base $2$
if, for all integers $s \ge 0$ and $n \ge t$, the points
$[\by_j]_n$, \ $s2^n \le j < (s+1)2^n$, form a
$(t,n,d')$-net in base $2$, counted with multiplicity
(see \cite[Chapter 4]{Nie92}).
For every $d' \in \NN$, there exists a $(t,d')$-sequence
in base $2$ with $t$ depending only on $d'$, for instance,
a Sobol' sequence \cite{Sob67} or a Niederreiter sequence
(see \cite[Chapter 4]{Nie92}).
For every $d \ge 2$, we fix such a $(t_d,d-1)$-sequence
$(\by_j)_{j \in \NN_0}$ in base $2$, where $t_d$ depends
only on $d$. For $d=2$, we take the van der Corput
sequence, so that $t_2=0$.

For $n \in \NN_0$ and $i \in [d]$, we define the point set $P^{(i)}_n \subset [0,1)^d$ as follows. If $n \ge t_d$, then $P^{(i)}_n$ consists of the points
$$
(j2^{-n}, [\by_j]_n), \quad 0 \le j < 2^n,
$$
with the first coordinate moved to the place $i$ (i.e., the points $(y_{j,1}, \ldots, y_{j,i-1}, j2^{-n}, y_{j,i}, \ldots, y_{j,d-1})$ with $(y_{j,1}, \ldots, y_{j,d-1}) := [\by_j]_n$). If $n < t_d$, then
$$P^{(i)}_n := (2^{-n}\ZZ)^d \cap [0,1)^d.$$
In both cases, the $i$th coordinates of the points of $P^{(i)}_n$ belong to $2^{-n}\ZZ$, and
\begin{equation} \label{net-size}
2^n \ \le \ \#P^{(i)}_n \ \le \ 2^{(d-1)t_d}2^n .
\end{equation}
For $d = 2$, $P^{(1)}_n$ is the Hammersley set.

\begin{lemma} \label{lemma:nets}
Let $n \ge t_d$ and $i \in [d]$. Then the following holds.

{\rm (i)} $P^{(i)}_n$ is a $(t_d, n, d)$-net in base $2$.

{\rm (ii)} If $0 \le k \le n - t_d$ and $B$ is an elementary box of volume $2^{-k}$, then $B$ contains exactly $2^{n-k}$ points of $P^{(i)}_n$, and $\varphi_B^{-1}(P^{(i)}_n \cap B)$ is a $(t_d, n - k, d)$-net, where $\varphi_B$ is the affine map of $[0,1)^d$ onto $B$ preserving the directions of the coordinates {(see \cite[Lemma 2.8]{Nie87} and \cite[Lemma 4.4]{Nie92})}.

{\rm (iii)} If $\bj \in \NN_0^d$ and $|\bj|_1 \ge n - t_d$, then every elementary box of shape $\bj$ contains at most $2^{t_d}$ points of $P^{(i)}_n$.
\end{lemma}

\begin{proof}
 (i) Since a permutation of the coordinates maps elementary boxes onto elementary boxes of the same volume, we may assume $i = 1$ (see also \cite[Lemma 4.22]{Nie92}). The points are distinct because of the first coordinate. Let $B = B_1 \times B'$ be an elementary box of volume $2^{t_d - n}$, where $B_1$ is a dyadic interval of length $2^{-m}$ and $B'$ an elementary box in $[0,1)^{d-1}$ of volume $2^{t_d - n + m}$. The indices $j$ with $j2^{-n} \in B_1$ form an aligned block of $2^{n-m}$ consecutive integers. If $n - m = t_d$, then $B' = [0,1)^{d-1}$, and $B$ contains exactly $2^{t_d}$ points. If $n - m > t_d$, then by the sequence property for this block, the points $[\by_j]_{n-m}$ form a $(t_d, n - m, d - 1)$-net, and $B'$ has volume $2^{t_d - (n - m)}$. Since membership in $B'$ is not changed by truncation after $n - m \le n$ digits, exactly $2^{t_d}$ points of the block lie in $B'$.

(ii) The map $\varphi_B$ maps every elementary box $B'$ of volume $2^{t_d - (n - k)}$ onto an elementary box of volume $2^{t_d - n}$ contained in $B$, which contains exactly $2^{t_d}$ points of $P^{(i)}_n$. The boxes $\varphi_B(B')$ of a fixed shape form a partition of $B$, which gives the number of points in $B$.

(iii) Choose $\bj' \le \bj$ with $|\bj'|_1 = n - t_d$. Every elementary box of shape $\bj$ is contained in an elementary box of shape $\bj'$, which contains exactly $2^{t_d}$ points.
\hfill
\end{proof}

For $\ba \in (0,1]^d$, put $[\bzero, \ba) := \prod_{i=1}^d[0, a_i)$.  For a finite {nonempty} set $Y \subset [0,1)^d$, we denote by $D^*(Y)$ its star discrepancy, i.e.,
$$
D^*(Y) \ := \ \sup\Bigg\{\bigg|\frac{\#(Y \cap [\bzero, \ba))}{\#Y} - |[\bzero, \ba)|\bigg|: \ \ba \in (0,1]^d\Bigg\}.
$$

{The following bound for the star discrepancy of nets is well known; see \cite[Theorem 3.1]{Nie87} and \cite[Theorems 4.5 and 4.6]{Nie92} for sharper explicit bounds, and \cite{Sob67} for the origin of such bounds in base $2$. For the convenience of the reader, we include a short proof of the simple form which we need.}

\begin{lemma} \label{lemma:discrepancy}
For integers $0 \le t \le k$ and a $(t, k, d)$-net $Y$ in base $2$, we have
$$
D^*(Y) \ \le \ d\,2^t(k - t + 1)^{d-1}2^{-k} .
$$
\end{lemma}

\begin{proof}
 Put $m := k - t$, and let $\ba \in (0,1]^d$. If $a_i = 1$, we put $B_{i,0} := [0,1)$ and $\Jj_i := \{0\}$. If $a_i < 1$, let
$$
a_i \ = \ \sum_{l=1}^\infty\alpha_{i,l}2^{-l}
$$
be the binary expansion with infinitely many zero digits, $\Jj_i := \{l \ge 1: \alpha_{i,l} = 1\}$, and for $l \in \Jj_i$ let
$$
B_{i,l} := \Bigg[\sum_{l'=1}^{l-1}\alpha_{i,l'}2^{-l'}, \ \sum_{l'=1}^{l}\alpha_{i,l'}2^{-l'}\Bigg),
$$
a dyadic interval of length $2^{-l}$. Then $[0, a_i)$ is the disjoint union of the $B_{i,l}$, $l \in \Jj_i$, and $[\bzero, \ba)$ is the disjoint union of the elementary boxes
$$
B_\bl \ := \ \prod_{i=1}^dB_{i,l_i}, \quad \bl \in \Jj_1 \times \cdots \times \Jj_d.
$$
  If $|\bl|_1 \le m$, then $B_\bl$ is a union of elementary boxes of volume $2^{-m} = 2^{t-k}$, and hence $\#(Y \cap B_\bl) = 2^k|B_\bl|$. Let $U$ be the union of the boxes $B_\bl$ with $|\bl|_1 > m$. For such $\bl$, let $i_0 \in [d]$ be the smallest index with $l_1 + \cdots + l_{i_0} > m$, and put $l' := m - (l_1 + \cdots + l_{i_0-1})$, so that $0 \le l' < l_{i_0}$. Let $\tilde B$ be the dyadic interval of length $2^{-l'}$ containing $B_{i_0,l_{i_0}}$; it is determined by $l'$ and the first $l'$ binary digits of $a_{i_0}$. Then
$$
B_\bl \ \subset \ \prod_{i=1}^{i_0-1}B_{i,l_i} \times \tilde B \times [0,1)^{d-i_0},
$$
 an elementary box of volume $2^{-m}$, which is determined by $i_0$ and $(l_i)_{i < i_0}$ with $l_1 + \cdots + l_{i_0-1} \le m$. Hence, $U$ is covered by at most $d(m + 1)^{d-1}$ elementary boxes of volume $2^{-m}$, each of which contains exactly $2^t$ points of $Y$. Therefore, both $2^{-k}\#(Y \cap U)$ and $|U|$ are at most $d(m + 1)^{d-1}2^{-m}$, and
$$
\big|2^{-k}\#(Y \cap [\bzero, \ba)) - |[\bzero, \ba)|\big|
\ = \
\big|2^{-k}\#(Y \cap U) - |U|\big|
\ \le \
 d(m + 1)^{d-1}2^{-m} .
$$
\hfill
\end{proof}

For $u \subset [d]$, let
$$\partial_u := \prod_{i \in u}\partial_i.$$
 {The following lemma is the Koksma--Hlawka inequality (see \cite[Chapter 2]{Nie92} and \cite{DP10}), combined with the fact that the variation in the sense of Hardy and Krause of a function $v \in C^d([0,1]^d)$ is bounded by
	$$\sum_{\emptyset \not= u \subset [d]}\sup_{\bx \in [0,1]^d}|\partial_uv(\bx)|.$$
	For completeness, we give the short proof via the Hlawka--Zaremba identity.}

\begin{lemma} \label{lemma:KH}
 For a finite nonempty set $Y \subset [0,1)^d$ and a function $v \in C^d([0,1]^d)$, we have
$$
\Bigg|\frac{1}{\#Y}\sum_{\by \in Y}v(\by) - \int_{[0,1]^d}v\Bigg|
\ \le \
D^*(Y)\sum_{\emptyset \not= u \subset [d]}\ \sup_{\bx \in [0,1]^d}|\new{\partial_uv}(\bx)| .
$$
\end{lemma}

\begin{proof}
Iterating the identity
$$
v(\bx) \ = \ v(\bx_{\{i\} \to 1}) - \int_{x_i}^1\new{\partial_iv}(\bx_{\{i\} \to z_i})\,\rd z_i
$$
in every coordinate, where $\bx_{\{i\} \to z_i}$ is the point $\bx$ with the $i$th coordinate replaced by $z_i$, we obtain for $\bx \in [0,1]^d$,
$$
v(\bx) \ = \ v(\bone) + \sum_{\emptyset \not= u \subset [d]}(-1)^{\#u}\int_{\prod_{i \in u}[x_i, 1]}\new{\partial_uv}(\bz_u, \bone)\,\rd\bz_u,
$$
where $(\bz_u, \bone)$ is the point with the coordinates $z_i$ for $i \in u$, and $1$ otherwise. We integrate against the difference of the empirical measure of $Y$ and the Lebesgue measure. The constant term cancels, and by Fubini's theorem the term for $u$ is
$$
(-1)^{\#u}\int_{[0,1]^u}\new{\partial_uv}(\bz_u, \bone)\,\delta_Y(\bz_u)\,\rd\bz_u,
$$
where $\delta_Y(\bz_u)$ is the local discrepancy of the box
$$
\prod_{i \in u}[0, \new{z_i}] \times [0,1]^{[d] \setminus u}.
$$
 By a limit argument with half-open boxes, $|\delta_Y(\bz_u)| \le D^*(Y)$.
\hfill
\end{proof}

 For $m \in \NN_0$, denote by $\Pp_m$ the space of polynomials on $\RRd$ of degree at most $m$ in each variable. {The following facts on polynomials are classical (Markov's inequality and the equivalence of norms on the finite-dimensional space $\Pp_m$, see \cite[Chapter 4]{DL93}); we state them in the form which we need.}

\begin{lemma} \label{lemma:poly}
 Let $m \in \NN_0$. Then there is a constant $c_m$ depending only on $m$ and $d$ such that for every $v \in \Pp_m$,
$$
 \sum_{\emptyset \not= u \subset [d]}\ \sup_{\bx \in [0,1]^d}|\new{\partial_uv}(\bx)| \ \le \ c_m\sup_{\bx \in [0,1]^d}|v(\bx)|,
\quad \text{and} \quad
 \sup_{\bx \in [0,1]^d}|v(\bx)| \ \le \ c_m\int_{[0,1]^d}|v| .
$$
 Moreover, $\new{\partial_uv} = 0$ for all $u \not= \emptyset$ if $m = 0$.
\end{lemma}

\begin{proof}
By Markov's inequality \cite[Chapter 4]{DL93},
 $$\sup_{x \in [0,1]}|\new{w}'(x)| \le 2m^2\sup_{x \in [0,1]}|\new{w}(x)|$$
 for every univariate polynomial $\new{w}$ of degree at most $m$. Applying it successively in the variables $x_i$, $i \in u$, we get
$$
 \sup_{\bx \in [0,1]^d}|\new{\partial_uv}(\bx)| \ \le \ (2m^2)^{\#u}\sup_{\bx \in [0,1]^d}|v(\bx)| .
$$
 The second inequality is the equivalence of two norms on the finite-dimensional space $\Pp_m$.
\hfill
\end{proof}

\subsection{The quadrature lemma}

In this subsection, we estimate the error of the quasi-Monte Carlo rules on the point sets $P^{(i)}_n$ for piecewise polynomials.

For a function $v$ on $[0,1)^d$, $n \in \NN_0$ and $i \in [d]$, the quasi-Monte Carlo rule with the nodes $P^{(i)}_n$ is
$$
I^{(i)}_n(v) := \frac{1}{\#P^{(i)}_n}\sum_{\by \in P^{(i)}_n}v(\by),
$$
and we denote by
$$
L^{(i)}_n(v) := I^{(i)}_n(v) - \int_{[0,1)^d}v
$$
its error. For $1 \le \sigma < \infty$ and $k \in \ZZ$, we put
\begin{equation} \label{kappa}
\chi_\sigma(k) :=
\begin{cases}
(1 + |k|)^{d-1}\,2^{-|k|}, & k \le 0,\\
2^{k/\sigma}, & k > 0 .
\end{cases}
\end{equation}
In the application below, $v$ is a piecewise polynomial on elementary boxes of shape $\bj$, and $|\bj|_1 - n$ measures the resolution of the net relative to the pieces of $v$: if $k = |\bj|_1 - n \le 0$, then every piece contains about $2^{|k|}$ points of the net (the piece is resolved with $|k|$ extra binary digits), and if $k > 0$, then most pieces contain no point of the net (the piece is unresolved).

\begin{lemma}[Quadrature lemma] \label{lemma:quad}
 Let $m, n \in \NN_0$, $\bj \in \NN_0^d$, $i \in [d]$, and let $v$ be a function on $[0,1)^d$ whose restriction to every elementary box of shape $\bj$ is the restriction of a polynomial from $\Pp_m$. Then for every $1 \le \sigma < \infty$, we have
\begin{equation} \label{quad}
 |L^{(i)}_n(v)| \ \le \ C_m\,\chi_\sigma(|\bj|_1 - n)\,\Bigg(\int_{[0,1)^d}|v|^\sigma\Bigg)^{1/\sigma},
\end{equation}
 where $C_m$ depends only on $m$, $d$ and $t_d$.
\end{lemma}

\begin{proof}
We write $P := P^{(i)}_n$, $s := |\bj|_1$ and, for an elementary box $B$ of shape $\bj$,
$$
a_B := \Bigg(|B|^{-1}\int_B|v|^\sigma\Bigg)^{1/\sigma},
\qquad\text{so that}\qquad
 \sup_{\bx \in B}|v(\bx)| \ \le \ c_m|B|^{-1}\int_B|v| \ \le \ c_ma_B
$$
by Lemma \ref{lemma:poly} and H\"older's inequality. Note that
$$
\int_{[0,1)^d}|v| \ \le \ \Bigg(\int_{[0,1)^d}|v|^\sigma\Bigg)^{1/\sigma} \ =: \ \|v\|_\sigma .
$$

 {\it Case 1: $n \ge t_d$ and $s \le n - t_d$.} Put $k := n - s \ge t_d$. By Lemma \ref{lemma:nets}(ii), every elementary box $B$ of shape $\bj$ contains exactly $2^k$ points of $P$, and $Y_B := \varphi_B^{-1}(P \cap B)$ is a $(t_d, k, d)$-net. Since $2^{-n} = |B|\,2^{-k}$ and the boxes of shape $\bj$ form a partition of $[0,1)^d$, we have
$$
L^{(i)}_n(v) \ = \ \sum_{B \in \cB_\bj}|B|\Bigg(2^{-k}\sum_{\by \in Y_B}v(\varphi_B(\by)) - \int_{[0,1]^d}v \circ \varphi_B\Bigg),
$$
 where the sum is taken over all elementary boxes $B$ of shape $\bj$, and $v \circ \varphi_B$ is extended to $[0,1]^d$ as a polynomial from $\Pp_m$. By Lemmas \ref{lemma:KH}, \ref{lemma:discrepancy} and \ref{lemma:poly}, the term in the brackets is bounded by
$$
 d\,2^{t_d}(k + 1)^{d-1}2^{-k}\,c_m^2\int_{[0,1]^d}|v \circ \varphi_B| \ = \ d\,2^{t_d}c_m^2(k + 1)^{d-1}2^{-k}\,|B|^{-1}\int_B|v| .
$$
Summing over $B$ gives
$$
 |L^{(i)}_n(v)| \ \le \ d\,2^{t_d}c_m^2\,\chi_\sigma(s - n)\|v\|_\sigma .
$$

 {\it Case 2: $n \ge t_d$ and $s > n - t_d$.} By Lemma \ref{lemma:nets}(iii), every box of shape $\bj$ contains at most $2^{t_d}$ points of $P$. Let $\Hh$ be the set of boxes of shape $\bj$ which contain a point of $P$; then $\#\Hh \le 2^n$. By H\"older's inequality for the sum over $\Hh$ and $|B| = 2^{-s}$,
$$
\begin{aligned}
\frac{1}{\#P}\sum_{\by \in P}|v(\by)|
& \ \le \
 c_m2^{t_d}2^{-n}\sum_{B \in \Hh}a_B
\ \le \
 c_m2^{t_d}2^{-n}2^{n(1 - 1/\sigma)}\Bigg(\sum_{B \in \cB_\bj}a_B^\sigma\Bigg)^{1/\sigma}
\\
& \ = \
 c_m2^{t_d}2^{(s - n)/\sigma}\|v\|_\sigma .
\end{aligned}
$$
 If $s > n$, this is $c_m2^{t_d}\chi_\sigma(s - n)\|v\|_\sigma$. If $n - t_d < s \le n$, then $\chi_\sigma(s - n) \ge 2^{-t_d}$, and it is at most
$$
 c_m2^{t_d}\|v\|_\sigma \ \le \ c_m2^{2t_d}\chi_\sigma(s - n)\|v\|_\sigma .
$$
Together with
$$
\bigg|\int_{[0,1)^d}v\bigg| \ \le \ \|v\|_\sigma \ \le \ 2^{t_d}\chi_\sigma(s - n)\|v\|_\sigma
$$
(for $s > n$ even $\|v\|_\sigma \le \chi_\sigma(s - n)\|v\|_\sigma$), this proves \eqref{quad}.

 {\it Case 3: $n < t_d$.} Then $P = (2^{-n}\ZZ)^d \cap [0,1)^d$ and $\#P = 2^{dn}$. If $s \le n$, then $j_l \le n$ for all $l \in [d]$, and every box $B$ of shape $\bj$ contains exactly $2^{dn}|B|$ points of $P$. Hence the error on $B$ is at most $2|B|\sup_{\bx \in B}|v(\bx)| \le 2c_m\int_B|v|$, and
$$
 |L^{(i)}_n(v)| \ \le \ 2c_m\|v\|_\sigma \ \le \ 2c_m2^{t_d}\chi_\sigma(s - n)\|v\|_\sigma .
$$
If $s > n$, every box of shape $\bj$ contains at most
$$
2^{dn}\prod_{l=1}^d\max\{2^{-n}, 2^{-j_l}\}
$$
points of $P$, and H\"older's inequality for the weighted sum, as in Case 2, gives
$$
\frac{1}{\#P}\sum_{\by \in P}|v(\by)|
\ \le \
 c_m\Bigg(2^s\prod_{l=1}^d\max\{2^{-n}, 2^{-j_l}\}\Bigg)^{1/\sigma}\|v\|_\sigma
\ \le \
 c_m2^{t_d/\sigma}2^{(s - n)/\sigma}\|v\|_\sigma,
$$
since
$$
2^s\prod_{l=1}^d\max\{2^{-n}, 2^{-j_l}\} \ = \ \prod_{l=1}^d\max\{2^{j_l - n}, 1\} \ \le \ 2^s \ \le \ 2^{t_d}2^{s - n}.
$$
Together with
$$
\bigg|\int_{[0,1)^d}v\bigg| \ \le \ \|v\|_\sigma \ \le \ 2^{(s - n)/\sigma}\|v\|_\sigma,
$$
this gives \eqref{quad} for $s > n$.
\hfill
\end{proof}

\begin{remark}
{\rm
 {The proof of Lemma \ref{lemma:quad} combines the classical tools of Lemmas \ref{lemma:nets}--\ref{lemma:poly}. }For $m = 0$, the error in Case 1 of the proof vanishes, i.e., resolved piecewise constant functions are integrated exactly{; this exactness of nets is well known, see, e.g., \cite[Lemma 5]{GDMS26}}. For $m \ge 1$, resolved functions are not necessarily integrated exactly, but the error decays as $(k + 1)^{d-1}2^{-k}$ in the number $k$ of the extra binary digits. The rate $2^{-k}$ of the discrepancy is important for the summation over the blocks in Section \ref{sec:proof}. {For error bounds of quasi-Monte Carlo rules based on nets for Haar wavelet spaces and spaces of dominating mixed smoothness, see, e.g., \cite{Ent97} and \cite{GDMS26}.}
}
\end{remark}

\subsection{Discretized spline projections}

We now replace the integrals $b_\bs(g)$ in \eqref{E_m} by net averages. Fix $i \in [d]$. { We omit the dependence on $i$ in the notation $\tilde I_{D,n}$ and $\tilde b_\bs$.} For $D \in \cD_\bm$, $n \in \NN_0$ and a function $w$ on $D$, let
$$
\tilde I_{D,n}(w) := \frac{|D|}{\#P^{(i)}_n}\sum_{\by \in P^{(i)}_n}w(\varphi_D(\by))
$$
be the quasi-Monte Carlo rule $I^{(i)}_n$ for $\int_Dw$, transported to $D$ by $\varphi_D$, where $\varphi_D$ is the affine map of $[0,1)^d$ onto $D$ preserving the directions of the coordinates. We define
$$
\tilde b_\bs(g) := \sum_{D \in \cD_\bm,\ D \subset \supp N_{\bm,\bs}}\tilde I_{D,n}(gN_{\bm,\bs}),
\qquad
\tilde E^{(i)}_{\bm,n}g := \sum_{\bs \in \cI(\bm)}\big(G_\bm^{-1}\tilde b(g)\big)_\bs N_{\bm,\bs}.
$$
The operator $\tilde E^{(i)}_{\bm,n}$ is linear, uses the values of $g$ at the $\ell^d2^{|\bm|_1}\#P^{(i)}_n$ points $\varphi_D(\by)$, $D \in \cD_\bm$, $\by \in P^{(i)}_n$, and its range is {contained in} $V_\bm$. By \eqref{Gram-inverse}, the operators $E_\bm$ and $\tilde E^{(i)}_{\bm,n}$ are bounded on $C(\TTd)$.

\begin{theorem} \label{thm:Etilde}
Let $1 \le \sigma < \infty$, $n \in \NN_0$, $i \in [d]$, $\bm, \bk \in \NN_0^d$ with $\bm \le \bk$, and $g \in V_\bk$. Then for every $\bx \in \TTd$, we have
\begin{equation} \label{Etilde}
\big|(\tilde E^{(i)}_{\bm,n} - E_\bm)g(\bx)\big| \ \le \ C\,\chi_\sigma(|\bk|_1 - |\bm|_1 - n)\,\big(\cM|g|^\sigma(\bx)\big)^{1/\sigma}.
\end{equation}
\end{theorem}

\begin{proof}
{\it Step 1: the error on one cell.} Let $D \in \cD_\bm$ and $\bs$ be such that $D \subset \supp N_{\bm,\bs}$, and put $w := (gN_{\bm,\bs}) \circ \varphi_D$. Since $h_{k_l}/h_{m_l} = 2^{-(k_l - m_l)}$ for $l \in [d]$, the cells of shape $\bk$ contained in $D$ are the images under $\varphi_D$ of the elementary boxes of shape $\bk - \bm$. On every such box, $w$ is the product of two polynomials from $\Pp_{\ell - 1}$, i.e., a polynomial from $\Pp_{2\ell - 2}$. Since
$$
\tilde I_{D,n}(gN_{\bm,\bs}) - \int_D gN_{\bm,\bs} \ = \ |D|\,L^{(i)}_n(w)
$$
and $|\bk - \bm|_1 = |\bk|_1 - |\bm|_1$, from Lemma \ref{lemma:quad}, applied to polynomials of degree at most $2\ell - 2$ in each variable, and $0 \le N_{\bm,\bs} \le 1$, we get
$$
\Big|\tilde I_{D,n}(gN_{\bm,\bs}) - \int_DgN_{\bm,\bs}\Big| \ \le \ C\chi\,|D|\,\bar g_D,
\qquad
\bar g_D := \Bigg(|D|^{-1}\int_D|g|^\sigma\Bigg)^{1/\sigma},
$$
where $\chi := \chi_\sigma(|\bk|_1 - |\bm|_1 - n)$. Hence, $e_\bs := \tilde b_\bs(g) - b_\bs(g)$ satisfies
$$
|e_\bs| \ \le \ C\chi\sum_{D \in \cD_\bm,\ D \subset \supp N_{\bm,\bs}}|D|\,\bar g_D .
$$

{\it Step 2: the inverse Gram matrix.} Let $\bx \in D_0 \in \cD_\bm$. Then
$$
(\tilde E^{(i)}_{\bm,n} - E_\bm)g(\bx) \ = \ \sum_{\bs \in \cI(\bm)}\big(G_\bm^{-1}e\big)_\bs N_{\bm,\bs}(\bx),
$$
and $N_{\bm,\bs}(\bx) \not= 0$ only for at most $\ell^d$ indices $\bs$, which are within the cyclic index distance $\ell$ of the index of $D_0$ in each coordinate. For a cell $D \in \cD_\bm$, at most $\ell^d$ indices $\bs'$ satisfy $D \subset \supp N_{\bm,\bs'}$, and they are within the cyclic index distance $\ell$ of the index of $D$. Denote by $\bj(D) \in \ZZ^d$ the index difference between $D$ and $D_0$, where in each coordinate we choose the representative modulo $L_{m_l}$ of the smallest absolute value (breaking ties consistently). By \eqref{Gram-inverse} and Step 1, the factor $|D|$ cancels, and we obtain
$$
\big|(\tilde E^{(i)}_{\bm,n} - E_\bm)g(\bx)\big| \ \le \ C\chi\sum_{D \in \cD_\bm}\rho_1^{|\bj(D)|_1}\bar g_D,
$$
with some $\rho_0 < \rho_1 < 1$ depending only on $\ell$ and $d$.

{\it Step 3: the maximal function.} Let $D \in \cD_\bm$ and $\bj = \bj(D)$. We lift $D$ periodically to the cell of shape $\bm$ in $\RRd$ at the offset $\bj$ from $D_0$, and denote by $\hat D$ the smallest box consisting of cells of shape $\bm$ which contains this lift and $D_0$. Then the side lengths of $\hat D$ are at most $1$, $\bx \in \hat D$, and
$$
|\hat D| \ = \ |D|\prod_{l=1}^d(|j_l| + 1).
$$
 By periodicity, the integrals of $|g|^\sigma$ over $D$ and over its lift coincide, and hence,
$$
\bar g_D^\sigma \ \le \ \frac{|\hat D|}{|D|}\,\frac{1}{|\hat D|}\int_{\hat D}|g|^\sigma \ \le \ \prod_{l=1}^d(|j_l| + 1)\,\cM|g|^\sigma(\bx).
$$
Since different cells $D$ have different index differences $\bj(D)$, and $\sigma \ge 1$, we obtain
$$
\big|(\tilde E^{(i)}_{\bm,n} - E_\bm)g(\bx)\big|
\ \le \
C\chi\,\big(\cM|g|^\sigma(\bx)\big)^{1/\sigma}\sum_{\bj \in \ZZ^d}\rho_1^{|\bj|_1}\prod_{l=1}^d(|j_l| + 1)
\ \le \
C\chi\,\big(\cM|g|^\sigma(\bx)\big)^{1/\sigma}.
$$
\hfill
\end{proof}

Note that for the resolved functions ($|\bk|_1 \le |\bm|_1 + n$) the error is not zero, but it is at most
$$
C(j + 1)^{d-1}2^{-j}\big(\cM|g|^\sigma\big)^{1/\sigma}, \quad j \ := \ |\bm|_1 + n - |\bk|_1 \ \ge \ 0,
$$
where $j$ is the number of extra binary digits.
 The bound is pointwise, so that the vector-valued maximal inequality of Lemma \ref{lemma:FS} applies.

\section{A Littlewood--Paley theorem for orthogonal spline projections}
\label{sec:Lp}

In this section, we prove the properties of the projections $E_\bm$ and $\Delta_\bn$ in $L_p(\TTd)$ which play the role of the Littlewood--Paley theory of the Haar system. We use only the spaces $V_k$ and the orthogonal projections onto them, not a particular basis. Any basis adapted to these spaces can be used to describe them. For instance, the periodized orthonormal spline wavelets of Battle and Lemari\'e and the compactly supported semi-orthogonal spline wavelets of Chui and Wang \cite{Chui92} at the scale $k$ span the same space $V_k \ominus V_{k-1}$, and so do the functions of the periodic orthonormal spline system of Lemma \ref{lemma:uncond} below which belong to the knots of level $k$. The individual basis functions may differ; only these grouped spans matter.

{In one variable, pointwise bounds of orthogonal spline projections by the Hardy--Littlewood maximal function are classical; they are based on the exponential decay of the inverse Gram matrix \cite{Dom72, Dom76}, see, e.g., Ciesielski \cite{Cie75}. For periodic splines with arbitrary knots, such a bound is \cite[Theorem 3.13]{KP19}. For the convenience of the reader, we give the short proof for our uniform knots, which covers the multivariate operators $E_\bm$ and $\Delta_\bn$ as well.}

\begin{lemma} \label{lemma:kernel}
For all $\bm, \bn \in \NN_0^d$, all locally integrable functions $g$ on $\TTd$ and $\bx \in \TTd$, we have
$$
|E_\bm g(\bx)| \ \le \ C\,\cM g(\bx),
\qquad
|\Delta_\bn g(\bx)| \ \le \ 2^dC\,\cM g(\bx).
$$
In particular, $E_\bm$ and $\Delta_\bn$ are bounded on $L_\infty(\TTd)$ and on $L_p(\TTd)$, $1 < p < \infty$, uniformly in $\bm$ and $\bn$.
\end{lemma}

\begin{proof}
In one variable,
$$E_kg(x) = \int_\TT K_k(x, z)g(z)\,\rd z$$
 with the kernel
$$
K_k(x, z) \ = \ \sum_{s=0}^{L_k - 1}\ \sum_{s'=0}^{L_k - 1}(G_k^{-1})_{s,s'}N_{k,s}(x)N_{k,s'}(z),
\qquad G_k = h_k\Xi_k .
$$
 Let $x$ and $z$ lie in the cells of level $k$ with the indices $j$ and $j'$. Only the indices $s$ within the cyclic distance $\ell$ of $j$ and $s'$ within the cyclic distance $\ell$ of $j'$ contribute, and by \eqref{Gamma-inverse},
$$
 |K_k(x, z)| \ \le \ C\,h_k^{-1}\rho_0^{|j - j'|_{\rm per}} .
$$
For $E_\bm$, the kernel is the product of $d$ univariate kernels. Let $\bx$ lie in the cell $D_0 \in \cD_\bm$. Splitting the integral over the cells $D \in \cD_\bm$ and using the boxes $\hat D$ from Step 3 of the proof of Theorem \ref{thm:Etilde}, we get
$$
|E_\bm g(\bx)|
\ \le \
C\sum_{D \in \cD_\bm}\rho_0^{|\bj(D)|_1}\frac{1}{|D|}\int_D|g|
\ \le \
C\,\cM g(\bx)\sum_{\bj \in \ZZ^d}\rho_0^{|\bj|_1}\prod_{l=1}^d(|j_l| + 1).
$$
The bound for $\Delta_\bn$ follows, since $\Delta_\bn$ is a sum of at most $2^d$ operators $\pm E_\bm$. The boundedness on $L_p$ follows from the boundedness of $\cM$ on $L_p$, which is a particular case of Lemma \ref{lemma:FS}.
\hfill
\end{proof}

The following univariate result is the key input. It is a consequence of a deep result of Keryan and Passenbrunner \cite{KP19}. For $\ell = 2$ and dyadic knots, it goes back to Bo\v{c}karev \cite{Boc75} for the Franklin system on $[0,1]$, and for orthonormal spline systems of arbitrary order with dyadic knots, to Ciesielski \cite{Cie79}{; see also Ciesielski and Figiel \cite{CF83} for spline bases with dyadic knots in classical function spaces on compact manifolds}.

\begin{lemma} \label{lemma:uncond}
Let $1 < p < \infty$. There is a constant $c_p \ge 1$ depending only on $p$ and $\ell$, such that for every $v \in L_p(\TT)$, every $m \in \NN_0$ and all signs $\varepsilon_k \in \{-1, 1\}$, we have
$$
\Bigg\|\sum_{k=0}^m\varepsilon_k\Delta_kv\Bigg\|_{L_p(\TT)} \ \le \ c_p\|v\|_{L_p(\TT)} .
$$
\end{lemma}

\begin{proof}
We order the knots $\{sh_k: 0 \le s < L_k\}$ level by level: the $\ell$ knots of $V_0$ first, and for $k \ge 1$, the knots of level $k$ which are not knots of level $k - 1$ after those of level $k - 1$, in any order. This sequence is dense in $\TT$, and each point occurs in it only once. Hence it is admissible in the sense of \cite{KP19}, i.e., it is a dense sequence in $\TT$ in which each point occurs at most $\ell$ times{ (see \cite[Section 1]{KP19}, where the order of the splines is denoted by $k$)}. In \cite{KP19}, the periodic orthonormal spline system of order $\ell$ corresponding to this sequence starts with an orthonormal basis of the space of periodic splines of order $\ell$ with the first $\ell$ knots as grid points, i.e., of $V_0$, and each further function spans the orthogonal complement of the previous space in the space with one more knot. By \cite[Theorem 1.1]{KP19}, this system is an unconditional basis of $L_p(\TT)$, $1 < p < \infty$. For every $k$, the span of its elements belonging to the knots up to level $k$ is $V_k$. Hence, $\Delta_k\new{v}$ is the sum of the terms of the expansion of $v$ which belong to the knots of level $k$. For $v \in L_2(\TT)$, this holds since both sides are orthogonal projections of $v$ onto $V_k \ominus V_{k-1}$. For general $v \in L_p(\TT)$, it follows by density, since both sides are continuous on $L_p(\TT)$: $\Delta_k$ by Lemma \ref{lemma:kernel}, and the coefficient functionals of the expansion since the functions of the system are bounded. Therefore, the claim follows from the unconditionality of the basis. Note that this identification uses only that, by the definition of the system in \cite{KP19}, for every $n \ge \ell$ the span of its first $n$ elements is the space of periodic splines of order $\ell$ with the first $n$ knots as grid points; in particular, for $n = L_k$ it is $V_k$. The choice of the orthonormal basis of the initial space $V_0$ plays no role, since $\Delta_0 = E_0$ is a single block.
\hfill
\end{proof}

\noindent
{\it Products of random signs.} For $i \in [d]$, let $\varepsilon^{(i)} = (\varepsilon^{(i)}_k)_{k \in \NN_0}$ be sequences of independent random signs, and let the $d$ sequences be independent. For $\bn \in \NN_0^d$, put
$$
\varepsilon_\bn \ := \ \varepsilon^{(1)}_{n_1}\cdots\varepsilon^{(d)}_{n_d}.
$$

{The following lemma is well known; for $\mathbb H = \RR$, it follows, e.g., from the hypercontractivity of Rademacher chaos due to Bonami \cite{Bon70}. For the convenience of the reader, we give the short proof by induction on $d$.}

\begin{lemma} \label{lemma:chaos}
Let $0 < p < \infty$ and let $\mathbb H$ be a Hilbert space. Then for every finitely supported family $(b_\bn)_{\bn \in \NN_0^d}$ in $\mathbb H$, we have
$$
c_{p,d}\Bigg(\sum_{\bn \in \NN_0^d}\|b_\bn\|^2\Bigg)^{1/2}
\ \le \
\Bigg(\EE\,\Bigg\|\sum_{\bn \in \NN_0^d}\varepsilon_\bn b_\bn\Bigg\|^p\Bigg)^{1/p}
\ \le \
C_{p,d}\Bigg(\sum_{\bn \in \NN_0^d}\|b_\bn\|^2\Bigg)^{1/2},
$$
with constants $0 < c_{p,d} \le C_{p,d}$ depending only on $p$ and $d$.
\end{lemma}

\begin{proof}
For $d = 1$, this is the Kahane--Khintchine inequality in the Hilbert space $\mathbb H$ \cite[Chapter 6]{HNVW17}, since
$$
\EE\,\Bigg\|\sum_{k \in \NN_0}\varepsilon_kb_k\Bigg\|^2 \ = \ \sum_{k \in \NN_0}\|b_k\|^2 .
$$
Let $d \ge 2$, and assume the claim for $d - 1$ and all Hilbert spaces. Write
$$
\Theta \ := \ \sum_{\bn \in \NN_0^d}\varepsilon_\bn b_\bn \ = \ \sum_{k \in \NN_0}\varepsilon^{(d)}_k\new{\Theta_k},
\qquad
\Theta_k \ := \ \sum_{\bn' \in \NN_0^{d-1}}\varepsilon^{(1)}_{n_1}\cdots\varepsilon^{(d-1)}_{n_{d-1}}\,b_{(\bn', k)},
$$
where $\Theta_k$ depends only on the first $d - 1$ sequences. For fixed values of these sequences, the case $d = 1$ gives
$$
\EE_d\|\Theta\|^p \ \asymp_p \ \Bigg(\sum_{k \in \NN_0}\|\Theta_k\|^2\Bigg)^{p/2} \ = \ \|(\Theta_k)_{k \in \NN_0}\|_{\ell_2(\mathbb H)}^p,
$$
where $\EE_d$ is the expectation with respect to $\varepsilon^{(d)}$. The sequence $(\Theta_k)_{k \in \NN_0}$ is a $(d-1)$-fold product sum with the coefficients $(b_{(\bn', k)})_{k \in \NN_0} \in \ell_2(\mathbb H)$, $\bn' \in \NN_0^{d-1}$. Taking the expectation with respect to the first $d - 1$ sequences and applying the induction hypothesis in the Hilbert space $\ell_2(\mathbb H)$, we obtain
$$
\EE\|\Theta\|^p \ \asymp_{p,d} \ \Bigg(\sum_{\bn' \in \NN_0^{d-1}}\sum_{k \in \NN_0}\|b_{(\bn', k)}\|^2\Bigg)^{p/2} .
$$
\hfill
\end{proof}

With $\mathbb H = \RR$, Lemma \ref{lemma:chaos} is the Khintchine inequality for $d$-fold products of independent random signs (for $d = 1$, the classical Khintchine inequality, see \cite[Chapter 6]{HNVW17}) used in the proof of the Littlewood--Paley theorem in $d$ variables.

\begin{theorem} \label{thm:LP}
Let $1 < p < \infty$. There is a constant $c'_p$ depending only on $p$, $d$ and $\ell$, such that for every $g \in L_p(\TTd)$, we have
\begin{equation} \label{LP-spline}
(c'_p)^{-1}\|g\|_p \ \le \ \Bigg\|\Bigg(\sum_{\bn \in \NN_0^d}|\Delta_\bn g|^2\Bigg)^{1/2}\Bigg\|_p \ \le \ c'_p\|g\|_p,
\end{equation}
and for every bounded sequence $(\alpha_\bn)_{\bn \in \NN_0^d}$ of real numbers, the series $\sum_{\bn \in \NN_0^d}\alpha_\bn\Delta_\bn g$ converges unconditionally in $L_p(\TTd)$, and
\begin{equation} \label{multiplier-spline}
\Bigg\|\sum_{\bn \in \NN_0^d}\alpha_\bn\Delta_\bn g\Bigg\|_p \ \le \ (c'_p)^2\sup_{\bn \in \NN_0^d}|\alpha_\bn|\,\|g\|_p .
\end{equation}
\end{theorem}

The proof follows the classical proof of the Littlewood--Paley theorem, in which the boundedness of the sign multipliers $\sum_k\varepsilon_k\Delta_k$ of the dyadic blocks is combined with averaging over random signs, see \cite[Vol. II, Chapter XV, Theorem (4.7) and p. 233]{Zyg02} for one variable and \cite[Theorem 11.4.3]{DTU18B} for $d$ variables. Here the univariate sign multipliers are bounded by Lemma \ref{lemma:uncond}, and the products of signs are handled by Lemma \ref{lemma:chaos}.{ Note that Theorem \ref{thm:LP} concerns the level blocks $\Delta_\bn$ of the orthogonal projections onto the tensor product spline spaces $V_\bm$, and does not depend on the choice of a basis of these spaces.}

\begin{proof}
We first prove \eqref{LP-spline} for $g \in V_{m\bone}$, $m \in \NN_0$, where $m\bone := (m, \ldots, m)$. Then $\Delta_\bn g = 0$ unless $\bn \le m\bone$. For fixed signs $\varepsilon^{(i)}_k$, $i \in [d]$, $0 \le k \le m$, the operator
$$\sum_{\bn \in \NN_0^d,\ \bn \le m\bone}\varepsilon_\bn\Delta_\bn$$
 is the composition of the univariate operators $\sum_{k=0}^m\varepsilon^{(i)}_k\Delta_k$ in the variables $x_i$, $i \in [d]$. By Lemma~\ref{lemma:uncond}, applied for almost every fixed value of the other variables, and Fubini's theorem, we get
$$
\Bigg\|\sum_{\bn \in \NN_0^d,\ \bn \le m\bone}\varepsilon_\bn\Delta_\bn g\Bigg\|_p \ \le \ c_p^d\|g\|_p .
$$
We take the $p$th power and the expectation, and use pointwise Lemma \ref{lemma:chaos} with $\mathbb H = \RR$. This gives the upper bound in \eqref{LP-spline}. Since the $\Delta_\bn$ are self-adjoint orthogonal projections, for $v \in L_{p'}(\TTd)$, $1/p + 1/p' = 1$, we have
$$
|\langle g, v\rangle|
\ = \
\Bigg|\sum_{\bn \in \NN_0^d,\ \bn \le m\bone}\langle\Delta_\bn g, \Delta_\bn v\rangle\Bigg|
$$
$$
\ \le \
\Bigg\|\Bigg(\sum_{\bn \in \NN_0^d}|\Delta_\bn g|^2\Bigg)^{1/2}\Bigg\|_p\Bigg\|\Bigg(\sum_{\bn \in \NN_0^d,\ \bn \le m\bone}|\Delta_\bn E_{m\bone}v|^2\Bigg)^{1/2}\Bigg\|_{p'},
$$
and the upper bound in $L_{p'}$, applied to $E_{m\bone}v$, {together with $\|E_{m\bone}v\|_{p'} \le C\|v\|_{p'}$ (Lemma \ref{lemma:kernel}), }gives the lower bound in \eqref{LP-spline}. For a general $g \in L_p(\TTd)$, \eqref{LP-spline} follows by approximation: $E_{m\bone}g \to g$ in $L_p$ as $m \to \infty$, by Lemma \ref{lemma:kernel} and the density of $\bigcup_{m \in \NN_0}V_{m\bone}$ in $L_p(\TTd)$; moreover, $\Delta_\bn E_{m\bone}g = \Delta_\bn g$ for $\bn \le m\bone$, and the square functions converge monotonically.

To prove \eqref{multiplier-spline}, let first $\cN \subset \NN_0^d$ be finite and $\tilde g := \sum_{\bn \in \cN}\alpha_\bn\Delta_\bn g$. Then $\Delta_\bn\tilde g = \alpha_\bn\Delta_\bn g$ for $\bn \in \cN$, and $\Delta_\bn\tilde g = 0$ otherwise. Hence, by \eqref{LP-spline},
$$
\|\tilde g\|_p
\ \le \
c'_p\Bigg\|\Bigg(\sum_{\bn \in \cN}|\alpha_\bn\Delta_\bn g|^2\Bigg)^{1/2}\Bigg\|_p
\ \le \
c'_p\sup_{\bn \in \NN_0^d}|\alpha_\bn|\,\Bigg\|\Bigg(\sum_{\bn \in \cN}|\Delta_\bn g|^2\Bigg)^{1/2}\Bigg\|_p .
$$
Since the square function of $g$ belongs to $L_p$, by the dominated convergence theorem the partial sums over finite sets $\cN$ form a Cauchy net in $L_p$. Hence, the series in \eqref{multiplier-spline} converges unconditionally in $L_p$, and \eqref{multiplier-spline} follows from the last inequality {by passing to the limit over finite sets $\cN$} and \eqref{LP-spline}.
\hfill
\end{proof}

We now derive the consequences of Theorem \ref{thm:LP} which we need.

\begin{lemma} \label{lemma:family}
Let $1 < p < \infty$, let $(\cN_\gamma)_{\gamma \in \Lambda}$ be a finite family of finite subsets of $\NN_0^d$ such that every $\bn \in \NN_0^d$ belongs to at most $s$ of them, and let $\theta_\gamma \in \{-1, 1\}$. Then for all functions $g_\gamma \in L_p(\TTd)$, $\gamma \in \Lambda$, we have
$$
\Bigg\|\sum_{\gamma \in \Lambda}\theta_\gamma\Delta_{\cN_\gamma}g_\gamma\Bigg\|_p
\ \le \
C_p\,s\Bigg\|\Bigg(\sum_{\gamma \in \Lambda}|g_\gamma|^2\Bigg)^{1/2}\Bigg\|_p .
$$
\end{lemma}

\begin{proof}
Let $v \in L_{p'}(\TTd)$ with $\|v\|_{p'} \le 1$. {We move each $\Delta_{\cN_\gamma}$ to $v$, which is possible because it is self-adjoint, and then estimate the sum over $\gamma$ pointwise by Cauchy--Schwarz and the integral by H\"older:}
$$
\Bigg|\Bigg\langle\sum_{\gamma \in \Lambda}\theta_\gamma\Delta_{\cN_\gamma}g_\gamma, v\Bigg\rangle\Bigg|
\ = \
\Bigg|\sum_{\gamma \in \Lambda}\theta_\gamma\langle g_\gamma, \Delta_{\cN_\gamma}v\rangle\Bigg|
\ \le \
\Bigg\|\Bigg(\sum_{\gamma \in \Lambda}|g_\gamma|^2\Bigg)^{1/2}\Bigg\|_p\Bigg\|\Bigg(\sum_{\gamma \in \Lambda}|\Delta_{\cN_\gamma}v|^2\Bigg)^{1/2}\Bigg\|_{p'} .
$$
Let $(\varepsilon_\gamma)_{\gamma \in \Lambda}$ be independent random signs. {At every point $\bx \in \TTd$, Khintchine's inequality (the case $d = 1$, $\mathbb H = \RR$ of Lemma \ref{lemma:chaos}, see \cite[Chapter 6]{HNVW17}) bounds the square function by the $p'$th moment of the random sum; integrating over $\bx$ and using Fubini's theorem, we obtain}
$$
\Bigg\|\Bigg(\sum_{\gamma \in \Lambda}|\Delta_{\cN_\gamma}v|^2\Bigg)^{1/2}\Bigg\|_{p'}
\ \le \
C_p\Bigg(\EE\,\Bigg\|\sum_{\gamma \in \Lambda}\varepsilon_\gamma\Delta_{\cN_\gamma}v\Bigg\|_{p'}^{p'}\Bigg)^{1/p'} .
$$
{If the signs $\varepsilon_\gamma$ are fixed, then}
$$
\sum_{\gamma \in \Lambda}\varepsilon_\gamma\Delta_{\cN_\gamma}v \ = \ \sum_{\bn \in \NN_0^d}\alpha_\bn\Delta_\bn v,
\qquad
\alpha_\bn \ := \ \sum_{\gamma \in \Lambda:\ \bn \in \cN_\gamma}\varepsilon_\gamma,
$$
and $|\alpha_\bn| \le s$. By \eqref{multiplier-spline} in $L_{p'}$, its norm is at most $(c'_{p'})^2s$. Taking the supremum over $v$ proves the lemma.
\hfill
\end{proof}

From now on, we use two kinds of multi-indices of levels in $\NN_0^d$, and we keep the following convention throughout the rest of the paper: $\bk$ always denotes a {\it sampling level}, i.e., the index of the piece $q_\bk(f) \in V_\bk$ of the quasi-interpolation representation \eqref{representation}, and $\bn$ always denotes a {\it projection level}, i.e., the index of the orthogonal projection $\Delta_\bn$. The multi-index $\bm$ denotes the shape of a spline space $V_\bm$ onto which we project.

 For $m \in \NN_0$, let
\begin{equation} \label{Pi}
 \Pi \ := \ \big\{(\bn, \bk) \in \NN_0^d \times \NN_0^d: \ \bn \le \bk, \ |\bk|_1 > m\big\}
\end{equation}
 be the set of pairs of a projection level $\bn$ and a sampling level $\bk$ above the sparse grid. Throughout Sections \ref{sec:Lp}--\ref{sec:proof}, $m \in \NN_0$ is fixed, and we often omit the dependence on $m$ in the notation. For a continuous function $f$ on $\TTd$, we write $f_\bk := q_\bk(f) \in V_\bk$, $\bk \in \NN_0^d$, and for a set $\Phi \subset \Pi$, we define
$$
R_\Phi f \ := \ \sum_{(\bn, \bk) \in \Phi}\Delta_\bn f_\bk .
$$

\begin{lemma} \label{lemma:R_Pi}
Let $1 < p < \infty$, $\max\{1/p, 1/2\} < r < \ell$ and $f \in W^r_p$. Then $\Delta_\bn f_\bk = 0$ unless $\bn \le \bk$. For every $\Phi \subset \Pi$, the series defining $R_\Phi f$ converges absolutely and uniformly. Moreover,
\begin{equation} \label{R_Pi}
 f - \sum_{\bk \in \NN_0^d,\ |\bk|_1 \le m}f_\bk \ = \ \sum_{\bk \in \NN_0^d,\ |\bk|_1 > m}f_\bk \ = \ R_\Pi f .
\end{equation}
\end{lemma}

\begin{proof}
The first claim holds since $f_\bk \in V_\bk$. By Lemma \ref{lemma:kernel} and \eqref{q_k-sup}, we have
$$
\|\Delta_\bn f_\bk\|_\infty \ \le \ C_{p,r}2^{-(r - 1/p)|\bk|_1}\|f\|_{W^r_p}.
$$
 For fixed $\bk$, there are at most $(|\bk|_1 + 1)^d$ levels $\bn \le \bk$, and there are at most $(j + 1)^{d-1}$ levels $\bk$ with $|\bk|_1 = j$. Since $r > 1/p$, this proves the absolute and uniform convergence. Finally,
$$
\sum_{\bn \in \NN_0^d,\ \bn \le \bk}\Delta_\bn f_\bk \ = \ E_\bk f_\bk \ = \ f_\bk,
$$
and \eqref{R_Pi} follows from \eqref{representation}.
\hfill
\end{proof}

 The following lemma shows that the pairs with a small difference $|\bk - \bn|_1$ relative to $|\bk|_1 - m$ give an error of the optimal order.

\begin{lemma} \label{lemma:near}
 Let $1 < p < \infty$, $\max\{1/p, 1/2\} < r < \ell$ and $f \in W^r_p$. Let $\Phi \subset \Pi$ be such that $|\bk - \bn|_1 < 2d(|\bk|_1 - m)$ for all $(\bn, \bk) \in \Phi$. Then we have
$$
 \|R_\Phi f\|_p \ \le \ C_p\,2^{-rm}\|f\|_{p,r} .
$$
\end{lemma}

\begin{proof}
For $\bk \in \NN_0^d$, let $\cN_\bk := \{\bn: (\bn, \bk) \in \Phi\}$. Then
$$
 R_\Phi f \ = \ \sum_{j=1}^\infty\ \sum_{\bk \in \NN_0^d,\ |\bk|_1 = m + j}\Delta_{\cN_\bk}f_\bk .
$$
 Fix $j \ge 1$ and $\bn \in \NN_0^d$. Every $\bk$ with $|\bk|_1 = m + j$ and $\bn \in \cN_\bk$ is of the form $\bk = \bn + \bl$ with $\bl \in \NN_0^d$ and $|\bl|_1 = m + j - |\bn|_1 < 2dj$. Hence, there are at most $(2dj)^{d-1}$ of them. By Lemma \ref{lemma:family} with $s = (2dj)^{d-1}$, we obtain
$$
\begin{aligned}
 \Bigg\|\sum_{\bk \in \NN_0^d,\ |\bk|_1 = m + j}\Delta_{\cN_\bk}f_\bk\Bigg\|_p
& \ \le \
 C_p(2dj)^{d-1}\Bigg\|\Bigg(\sum_{\bk \in \NN_0^d,\ |\bk|_1 = m + j}|f_\bk|^2\Bigg)^{1/2}\Bigg\|_p
\\
& \ \le \
 C_p(2dj)^{d-1}2^{-r(m + j)}\|f\|_{p,r} .
\end{aligned}
$$
Summing over $j \ge 1$ proves the lemma, since for $r > 1/2$,
$$
\sum_{j=1}^\infty(2dj)^{d-1}2^{-rj} \ \le \ \sum_{j=1}^\infty(2dj)^{d-1}2^{-j/2} \ < \ \infty,
$$
which gives a constant $C_p$ independent of $r$.
\hfill
\end{proof}

\section{The algorithm}
\label{sec:algorithm}

 In this section, we define the algorithm $A_m$ and count its nodes. In Subsections \ref{subsec:tiles}--\ref{subsec:counting}, we construct the Whitney tiles, the near and far pairs, the blocks and their parameters in $d$ variables. For $d = 2$, such a construction (with the tile constant $3$), together with the corresponding lemmas, was introduced by K\"a{\ss}emodel, Neumayer and Ullrich in version~1 of \cite{KNU26}; for $d \ge 3$, it requires a larger tile constant (Remark \ref{rem:kappa}), blocks of $2^d - 1$ kinds with the signs of the inclusion--exclusion principle (Subsection \ref{subsec:blocks}), and { a unified choice of multiplicity bounds and over-resolutions for strips and full blocks in $d$ variables} (Subsection \ref{subsec:counting}). The construction does not depend on the sampling representation and the multiscale decomposition. The proofs of the lemmas of these subsections are given in Appendix \ref{sec:appendix}. In Subsection \ref{subsec:filter}, we define the filters by the quasi-interpolation operators, the algorithm $A_m$ and its nodes. For $m \in \NN_0$, recall the set $\Pi$ of pairs \eqref{Pi}.

\subsection{Whitney tiles with constant \texorpdfstring{$\kappa$}{kappa}}
\label{subsec:tiles}

In this subsection, we introduce the Whitney tiles which organize the pairs of a projection level and a sampling level in one coordinate. Let $\kappa \ge 3$ be an integer; later we will take $\kappa := 2d - 1$. For $j \in \NN_0$ and $H := 2^j$, we call a set of the form $\{\mu H, \ldots, (\mu + 1)H - 1\}$ with $\mu \in \NN_0$ a dyadic set of levels of length $H$. Let $n, k$ be integers with $0 \le n \le k$; in the application, $n = n_i$ and $k = k_i$ are the $i$th coordinates of a projection level $\bn$ and of a sampling level $\bk \ge \bn$, respectively. Denote by $j^*$ the largest number $j \in \NN_0$ such that
$$
\lfloor k/2^j\rfloor - \lfloor n/2^j\rfloor \ \ge \ \kappa,
$$
and put $j^* := 0$ if there is no such $j$. Put $H := 2^{j^*}$, $\mu := \lfloor n/H\rfloor$ and $\nu := \lfloor k/H\rfloor$. We define the Whitney tile of $(n, k)$ as the pair $\tau = (J, I)$ of the dyadic sets of levels
$$
J := \{\mu H, \ldots, (\mu + 1)H - 1\},
\qquad
I := \{\nu H, \ldots, (\nu + 1)H - 1\},
$$
which contain $n$ and $k$, respectively. For a tile $\tau = (J, I)$, we use the notations
$$
 H(\tau) := H, \quad j(\tau) := j^*, \quad l'(\tau) := \min J - 1, \quad c'(\tau) := \max J,
$$
$$
 l(\tau) := \min I - 1, \quad c(\tau) := \max I .
$$

\begin{lemma} \label{lemma:tiles}
{\rm (i)} The sets $J \times I$ of all tiles form a partition of $\{(n, k) \in \NN_0^2: n \le k\}$.

{\rm (ii)} For every $(n, k) \in J \times I$ of a tile $\tau$ with $H = H(\tau)$, we have
$$
(\kappa - 1)(H - 1) \ \le \ k - n \ \le \ 2\kappa H - 1,
\qquad
 c'(\tau) \le l(\tau) + 1,
\qquad
 c(\tau) - l'(\tau) \le 2\kappa H .
$$

{\rm (iii)} Every dyadic set of levels is the set $I$ of at most $2\kappa$ tiles, and the set $J$ of at most $2\kappa$ tiles.
\end{lemma}

Notice that by Lemma \ref{lemma:tiles}(ii), for every $(n, k) \in J \times I$ of a tile $\tau$, there holds the inequality
\begin{equation} \label{c-bound}
c(\tau) \ \le \ k + H(\tau) - 1 \ \le \ k + \frac{k - n}{\kappa - 1} .
\end{equation}
 Moreover, there are at most $(m + 1)/H$ dyadic sets of levels of length $H$ contained in $\{0, \ldots, m\}$. Hence, by Lemma \ref{lemma:tiles}(iii), we have
\begin{equation} \label{tiles-count}
 \#\{\tau: \ H(\tau) = H, \ c(\tau) \le m\} \ \le \ 2\kappa(m + 1)/H .
\end{equation}

\subsection{Near and far pairs}
\label{subsec:far}

In this subsection, we split the set $\Pi$ of \eqref{Pi} into the far pairs, which will be computed by the algorithm, and the near pairs, which will be left in the error. For $(\bn, \bk) \in \Pi$ and $i \in [d]$, denote by $\tau_i$ the tile of $(n_i, k_i)$, and put $c_i := c(\tau_i)$.

\begin{definition} \label{def:far}
For $i \in [d]$, let
$$
 \Pi_i \ := \ \Bigg\{(\bn, \bk) \in \Pi: \ n_i + \sum_{j \in [d],\ j \ne i}c_j \le m\Bigg\}
$$
and
$$\Pi_{\rm far} := \bigcup_{i \in [d]}\Pi_i \quad \text{and} \quad
\Pi_{\rm near} := \Pi \setminus \Pi_{\rm far}.$$
\end{definition}

\begin{lemma} \label{lemma:far-near}
Let $\kappa > d$.

 {\rm (i)} If $(\bn, \bk) \in \Pi_{\rm far}$, then $|\bn|_1 \le m$.

{\rm (ii)} If $(\bn, \bk) \in \Pi_{\rm near}$, then
$$
 |\bk - \bn|_1 \ < \ \frac{d(\kappa - 1)}{\kappa - d}\,(|\bk|_1 - m).
$$
 In particular, for $\kappa = 2d - 1$, we have $|\bk - \bn|_1 < 2d(|\bk|_1 - m)$.
\end{lemma}

\begin{remark} \label{rem:kappa}
{\rm
 The condition $\kappa > d$ is necessary for a near-pair estimate of this form. Indeed, let $3 \le \kappa \le d$, let $H$ be a power of $2$, $n_i := H - 1$ and $k_i := \kappa H$ for all $i \in [d]$, and $m := d\kappa H - (d + 1)$. The tile of $(n_i, k_i)$ has length $H$ and $c_i = (\kappa + 1)H - 1$, so that
$$
 n_i + \sum_{j \in [d],\ j \ne i}c_j - m \ = \ (d - \kappa)H + 1 \ > \ 0, \quad i \in [d],
$$
 i.e., the pair is near, with $|\bk|_1 - m = d + 1$ but
$$
|\bk - \bn|_1 \ = \ d\big((\kappa - 1)H + 1\big) \ \to \ \infty \quad \text{as} \quad H \to \infty.
$$
  For $d = 2$ and $\kappa = 3$, Lemma \ref{lemma:far-near}(ii) gives $|\bk - \bn|_1 < 4(|\bk|_1 - m)$, but for $d \ge 3$ the tile constant $3$ is not sufficient. We fix
$$
\kappa \ := \ 2d - 1
$$
from now on. Then the factor $2d$ is the same as $4$ for $d = 2$.
}
\end{remark}

\subsection{Blocks and the covering identity}
\label{subsec:blocks}

In this subsection, we cover the far pairs by boxes of projection levels and boxes of sampling levels, the blocks. The far pairs are covered by blocks of $2^d - 1$ kinds, one kind for every nonempty set $S \subset [d]$, with the signs of the inclusion--exclusion principle.

\begin{definition} \label{def:blocks}
A block is a pair $\gamma = (S, (\tau_j)_{j \in T})$, where $S \subset [d]$ is nonempty, and

{\rm (a)} if $S = \{i\}$, then $T = [d] \setminus \{i\}$, and $\gamma$ is called a strip with the free coordinate $i$;

{\rm (b)} if $\#S \ge 2$, then $T = [d]$, and $\gamma$ is called a full block;

\noindent
and $\tau_j$, $j \in T$, are tiles. Put $c(\tau_i) := 0$ for a free coordinate $i$, and for $i \in [d]$,
$$
 \beta_i \ := \ m - \sum_{j \in T,\ j \ne i}c(\tau_j).
$$
For $i \in S$ and $j \in T \setminus S$, define {(with the convention $\{0, \ldots, \beta\} := \emptyset$ for $\beta < 0$)}
$$
\cN^i :=
\begin{cases}
\{0, \ldots, \beta_i\} & \text{if $i$ is free},\\
J(\tau_i) \cap \{0, \ldots, \beta_i\} & \text{if } i \in T,
\end{cases}
\qquad
\cN^j := J(\tau_j),
$$
and for $j \in [d]$,
$$
\cK^j :=
\begin{cases}
\{\beta_j + 1, \beta_j + 2, \ldots\} & \text{if $j$ is free},\\
I(\tau_j) & \text{if } j \in T .
\end{cases}
$$
 Let $\cN_\gamma := \cN^1 \times \cdots \times \cN^d$, $\cK_\gamma := \cK^1 \times \cdots \times \cK^d$, and $\theta_\gamma := (-1)^{\#S + 1}$. Denote by $\Gamma_m$ the set of blocks $\gamma$ with
 $\cN_\gamma \not= \emptyset$ and $|\bk|_1 > m$ for some $\bk \in \cK_\gamma$. For $\gamma \in \Gamma_m$, the rectangle shape of $\gamma$ is $\bm_\gamma := (\max \cN^1, \ldots, \max \cN^d)$.
\end{definition}

\begin{remark}
{\rm
For $d = 2$, there are two kinds of strips, with the free coordinate $1$ or $2$, and the full blocks are those with $S = \{1, 2\}$, which have the sign $\theta_\gamma = -1$. For such a full block,
$$
 \cN^i \ = \ J(\tau_i) \cap \{0, \ldots, m - c(\tau_{i'})\}, \quad i = 1, 2,
$$
where $i'$ is the other coordinate. Thus a pair $(\bn, \bk) \in \Pi_1 \cap \Pi_2$ is covered by two strips with the sign $+1$ and one full block with the sign $-1$.
}
\end{remark}

\begin{lemma} \label{lemma:c-le-m}
 Every tile $\tau_j$ of a block $\gamma \in \Gamma_m$ satisfies $c(\tau_j) \le m$. In particular, $\Gamma_m$ is finite.
\end{lemma}

\begin{lemma} \label{lemma:covering}
For every $(\bn, \bk) \in \Pi$, we have
$$
 \sum_{\gamma \in \Gamma_m}\theta_\gamma\,1_{\cN_\gamma}(\bn)\,1_{\cK_\gamma}(\bk) \ = \ 1_{\Pi_{\rm far}}(\bn, \bk).
$$
\end{lemma}

\subsection{Parameters, properties of the blocks and counting}
\label{subsec:counting}

{ We use a single complexity parameter for both strips and full blocks. For a block $\gamma = (S, (\tau_j)_{j\in T})$, put $s_j := j(\tau_j)$ for $j\in T$. If $\gamma$ is a strip with $S=\{i\}$, put $i_*(\gamma):=i$. If $\gamma$ is a full block, let $i_*(\gamma)$ be the smallest index $i\in S$ such that $s_i=\min_{j\in S}s_j$.

\begin{definition} \label{def:parameters}
For $\gamma\in\Gamma_m$, define
\begin{equation} \label{block-complexity}
u_\gamma := \sum_{j\in T\setminus\{i_*(\gamma)\}}s_j,
\qquad
\mu_\gamma := 2^{u_\gamma},
\qquad
\zeta_\gamma := u_\gamma-\lfloor\sqrt{u_\gamma}\rfloor.
\end{equation}
The net resolution is
$$
\eta_\gamma := m + \zeta_\gamma - |\bm_\gamma|_1.
$$
A family is the set of all blocks $\gamma\in\Gamma_m$ with a given set $S$ and given tile exponents $(s_j)_{j\in T}$. Denote by $\mathfrak F$ the set of all families. The parameters $u_\gamma$, $\mu_\gamma$ and $\zeta_\gamma$ are constant on every family $F$, and we denote them by $u_F$, $\mu_F$ and $\zeta_F$.
\end{definition}

Notice that $0\le\zeta_\gamma\le u_\gamma$ and $\zeta_\gamma\ge u_\gamma-\sqrt{u_\gamma}$. The choice in \eqref{block-complexity} sacrifices a possibly sharper multiplicity bound in full blocks in order to use the same parameter for counting and for error estimation.}

\begin{lemma} \label{lemma:blocks}
 Let $\gamma \in \Gamma_m$.

 {\rm (i)} $\bn \le \bm_\gamma \le \bk$ for all $\bn \in \cN_\gamma$ and $\bk \in \cK_\gamma$, and $|\bm_\gamma|_1 \le m$. In particular, $\eta_\gamma \ge \zeta_\gamma \ge 0$.

 {\rm (ii)} For every $m' \in \NN_0$, we have
$$
 \#\{\bk \in \cK_\gamma: \ |\bk|_1 = m'\} \ \le \ \mu_\gamma .
$$

{\rm (iii)} Within a family, every $\bn \in \NN_0^d$ belongs to at most $(2\kappa)^d$ of the sets $\cN_\gamma$, and every $\bk \in \NN_0^d$ belongs to at most $(2\kappa)^d$ of the sets $\cK_\gamma$.

 {\rm (iv)} If $\gamma$ is a strip with the free coordinate $i$, then $(\bm_\gamma)_i + \eta_\gamma \le m$.
\end{lemma}

\begin{lemma} \label{lemma:counting}
{
{\rm (i)} For every family $F\in\mathfrak F$ and every $u\in\NN_0$, we have
\begin{equation} \label{family-count}
\#F\le C_d(m+1)^{d-1}2^{-u_F},
\qquad
\#\{F\in\mathfrak F: u_F=u\}\le C_d(1+u)^{d-1}.
\end{equation}
{\rm (ii)} }There holds the inequality
$$
\sum_{\gamma\in\Gamma_m}2^{\zeta_\gamma}\le C_d(m+1)^{d-1}.
$$
\end{lemma}

\begin{lemma} \label{lemma:family-sum}
Let $1/2 < \alpha \le 1$. Then we have
$$
\sum_{F \in \mathfrak F}\mu_F^{1/2}(1 + \zeta_F)^d\,2^{-\alpha\zeta_F} \ \le \ C_{d,\alpha} \ < \ \infty .
$$
\end{lemma}

\begin{remark}
\label{rem:balance}
{\rm
The same parameter $u_F$ controls the number of blocks in a family and the multiplicity of a block. The choice $\zeta_F=u_F-\lfloor\sqrt{u_F}\rfloor$ gives the cost factor $2^{\zeta_F-u_F}=2^{-\lfloor\sqrt{u_F}\rfloor}$ and the error factor
$$
\mu_F^{1/2}(1+\zeta_F)^d2^{-\alpha\zeta_F}
\le (1+u_F)^d2^{-(\alpha-1/2)u_F+\alpha\sqrt{u_F}},
\qquad \alpha=\min\{r,1\}>1/2.
$$
Both are summable over the families by \eqref{family-count}, and the choice of the net resolution is independent of $p$ and $r$. 
}
\end{remark}

\subsection{Filters, the algorithm and its nodes}
\label{subsec:filter}

 In this subsection, we define the algorithm $A_m$. It consists of the sparse grid quasi-interpolant and, for every block $\gamma \in \Gamma_m$, a correction term, which is the discretized orthogonal projection of the part $g_\gamma$ of $f$ with the sampling levels in $\cK_\gamma$ above the sparse grid. The function $g_\gamma$ is computed from the values of $f$ by a filter.

For a box of sampling levels
$$
 \cK \ = \ \{\bk \in \NN_0^d: \ l_i < k_i \le c_i, \ i \in [d]\}, \qquad -1 \le l_i < c_i,\quad l_i\in\ZZ,\quad c_i\in\NN_0\cup\{\infty\},
$$
we define the filter
\begin{equation} \label{filter}
 Q_\cK := \bigotimes_{i=1}^d(Q_{c_i} - Q_{l_i})
 = \sum_{\bj \in \prod_{i=1}^d\{l_i, c_i\}}(-1)^{\#\{i:\ j_i = l_i\}}\,Q_\bj .
\end{equation}

\begin{lemma} \label{lemma:filter}
Let $f \in C(\TTd)$ with
$$
\sum_{\bk \in \NN_0^d}\|q_\bk(f)\|_\infty \ < \ \infty .
$$
Then for every box $\cK$ of sampling levels, we have
$$
Q_\cK f \ = \ \sum_{\bk \in \cK}q_\bk(f)
$$
with absolute and uniform convergence. In particular, this holds for every $f \in W^r_p$ with $1 < p < \infty$ and $\max\{1/p, 1/2\} < r < \ell$.
\end{lemma}

\begin{proof}
 For $L \in \NN_0$ with $L > \max_i l_i$, let
$$\cK_L := \{\bk \in \cK: k_i \le L, \ i \in [d]\}.$$
 By telescoping in each coordinate, we have
$$
 \sum_{\bk \in \cK_L}q_\bk \ = \ \bigotimes_{i=1}^d(Q_{\min\{c_i,L\}} - Q_{l_i}).
$$
 By the assumption, the left-hand side applied to $f$ converges absolutely and uniformly as $L \to \infty$, and it remains to identify the limit pointwise. Let
$$T_\infty := \{i \in [d]: c_i = \infty\}.$$
  {For the coordinates $i \notin T_\infty$, the operators $Q_{c_i} - Q_{l_i}$ do not depend on $L$ when $L \ge \max_{i \notin T_\infty}c_i$, where the maximum is taken to be $0$ if $T_\infty=[d]$. Put
$$
 g \ := \ \bigotimes_{i \in [d] \setminus T_\infty}(Q_{c_i} - Q_{l_i})f .
$$
 By \eqref{locality}, $g(\bx)$ is a linear combination of a bounded number of values of $f$ at points whose coordinates $i \notin T_\infty$ lie on finite grids and whose coordinates $i \in T_\infty$ are equal to $x_i$. Hence, $g$ is continuous on $\TTd$, and for $L \ge \max_{i \notin T_\infty}c_i$,
$$
 \sum_{\bk \in \cK_L}q_\bk(f) \ = \ \bigotimes_{i \in T_\infty}(Q_L - Q_{l_i})\,g ,
$$
 where the operators act in the variables $x_i$, $i \in T_\infty$. Expanding the product, it suffices to show that $(\bigotimes_{i \in U}Q_L)v \to v$ uniformly on $\TTd$ for every $U \subset T_\infty$ and every $v \in C(\TTd)$. For a single variable $x_i$, this holds since the operators $Q_L$ are uniformly bounded on $C(\TT)$ and $Q_Lw \to w$ uniformly as $L\to\infty$ for every $w \in C(\TT)$ (see \cite[(10) and (16)]{Dung18}), hence uniformly on the compact set $\{v(\ldots, x_{i-1}, \cdot, x_{i+1}, \ldots)\} \subset C(\TT)$ of sections of the uniformly continuous function $v$. For several variables, it follows by writing $(\bigotimes_{i \in U}Q_L)v - v$ as a telescoping sum of differences in one variable at a time and using the uniform boundedness of $Q_L$ again.} The last statement follows from \eqref{q_k-sup}.
\hfill
\end{proof}

 Lemma \ref{lemma:filter} only uses the telescoping $q_k = Q_k - Q_{k-1}$. Note that it does not use an identity of the form $Q_\cK q_\bk(f) = 1_\cK(\bk)\,q_\bk(f)$, which holds for piecewise constant interpolation operators, but in general fails for quasi-interpolation operators (already $Q_0^2 \not= Q_0$ for some non-interpolatory sequences $\vartheta$). Therefore, we apply the filter to $f$ itself and subtract the pieces below the sparse grid. For a block $\gamma \in \Gamma_m$ and a function $f \in C(\TTd)$, we define
\begin{equation} \label{g-gamma-def}
 g_\gamma \ := \ Q_{\cK_\gamma}f - \sum_{\bk \in \cK_\gamma,\ |\bk|_1 \le m}f_\bk ,
\end{equation}
where $f_\bk = q_\bk(f)$ as in Section \ref{sec:Lp}. The sum is finite, and hence $g_\gamma$ is well defined for every continuous $f$. If $f \in W^r_p$ with $1 < p < \infty$ and $\max\{1/p, 1/2\} < r < \ell$, then by Lemma \ref{lemma:filter},
\begin{equation} \label{g-gamma}
 g_\gamma \ = \ \sum_{\bk \in \cK_\gamma,\ |\bk|_1 > m}f_\bk
\end{equation}
with absolute and uniform convergence.

\noindent
 {\it The sparse grid.} For $m \in \NN_0$, let
$$
 Q^{\rm SG}_mf := \sum_{\bk \in \NN_0^d,\ |\bk|_1 \le m}f_\bk,
\qquad
 \cG_m := \bigcup_{\bk \in \NN_0^d,\ |\bk|_1 = m}\Bigg(\prod_{i=1}^dh_{k_i}\ZZ\Bigg) \cap [0,1)^d .
$$
Since $h_{k-1}\ZZ \subset h_k\ZZ$, we have
$$
 \Bigg(\prod_{i=1}^dh_{k_i}\ZZ\Bigg) \cap [0,1)^d \ \subset \ \cG_m, \quad |\bk|_1 \le m,
$$
and
$$
 \#\cG_m \ \le \ \ell^d\binom{m + d - 1}{d - 1}2^m \ \le \ \ell^d(m + 1)^{d-1}2^m .
$$
 The operator $q_\bk$ is a signed sum of the $2^d$ operators $Q_{\bk'}$ with $k'_i \in \{k_i, k_i - 1\}$, $i \in [d]$. Hence, by \eqref{locality}, $Q^{\rm SG}_mf$, and $f_\bk(\bx)$ for every $\bx \in \TTd$ and $|\bk|_1 \le m$, are linear combinations of the values of $f$ on $\cG_m$. The set $\cG_m$ is the sparse grid (Smolyak grid) of \cite{Dung18}, scaled by $\ell^{-1}$.

\noindent
 {\it The algorithm.} For a block $\gamma \in \Gamma_m$, let $i(\gamma) := i$ if $\gamma$ is a strip with the free coordinate $i$, and $i(\gamma) := 1$ if $\gamma$ is a full block, and put
$$
\tilde E_\gamma \ := \ \tilde E^{(i(\gamma))}_{\bm_\gamma, \eta_\gamma}.
$$
 For $m \in \NN_0$, we define the linear operator $A_m$ on $C(\TTd)$ by
\begin{equation} \label{algorithm}
 A_mf \ := \ Q^{\rm SG}_mf + \sum_{\gamma \in \Gamma_m}\theta_\gamma\,\Delta_{\cN_\gamma}\tilde E_\gamma\,g_\gamma .
\end{equation}
By Lemma \ref{lemma:blocks}(i), $\bn \le \bm_\gamma$ for $\bn \in \cN_\gamma$, so that $\Delta_{\cN_\gamma}$ maps $V_{\bm_\gamma}$ into itself, and $\Delta_{\cN_\gamma}\tilde E_\gamma g_\gamma$ is computed from the values of $g_\gamma$ at the net points by linear algebra in $V_{\bm_\gamma}$. Thus, the correction term of a block $\gamma$ is computed in three steps: the values of $g_\gamma$ at the net points are computed from the values of $f$ by \eqref{g-gamma-def}; the coefficients of $\tilde E_\gamma g_\gamma$ in the B-spline basis of $V_{\bm_\gamma}$ are computed by the quasi-Monte Carlo rules and the inverse Gram matrix $G_{\bm_\gamma}^{-1}$; and $\Delta_{\cN_\gamma}$ is applied to the spline $\tilde E_\gamma g_\gamma \in V_{\bm_\gamma}$.

\noindent
 {\it The nodes.} For a block $\gamma \in \Gamma_m$, let
$$
X_\gamma := \big\{\varphi_D(\tilde\by): \ D \in \cD_{\bm_\gamma}, \ \tilde\by \in P^{(i(\gamma))}_{\eta_\gamma}\big\}
$$
be its net points. By \eqref{net-size},
$$
 \#X_\gamma \ \le \ 2^{(d-1)t_d}\ell^d2^{|\bm_\gamma|_1 + \eta_\gamma} \ = \ 2^{(d-1)t_d}\ell^d2^{m + \zeta_\gamma}.
$$
 For $\by \in X_\gamma$, let the stencil $\cS_\gamma(\by)$ be the set of the points at which the terms $Q_\bj f(\by)$ in \eqref{filter} for $\cK = \cK_\gamma$, with $j_i \not= -1$ for all $i \in [d]$, use the values of $f$; here all points are taken modulo $1$, i.e., as points of $\TTd = [0,1)^d$. We define the net-corrected sparse grid
$$
 X_m \ := \ \cG_m \bigcup \brac{\bigcup_{\gamma \in \Gamma_m}\ \bigcup_{\by \in X_\gamma}\cS_\gamma(\by)}.
$$

\begin{theorem} \label{thm:nodes}
 The operator $A_m$ is linear on $C(\TTd)$, and $A_mf$ depends only on the values of $f$ on $X_m$. Moreover,

 {\rm (i)} $\#X_m \le C(m + 1)^{d-1}2^m$;

 {\rm (ii)} $X_m \subset h_m\ZZ^d \cap [0,1)^d$, i.e., $X_m$ is contained in the full grid of mesh size $h_m = \ell^{-1}2^{-m}$;

 {\rm (iii)} if $X_m = \{\by^1, \ldots, \by^{n_m}\}$ with $n_m := \#X_m$, then there are functions $\psi_1, \ldots, \psi_{n_m}$ in the sparse grid spline space
$$
 V^{\rm SG}_m \ := \ \sum_{\bk \in \NN_0^d,\ |\bk|_1 \le m}V_\bk,
$$
 depending only on $m$, $d$ and $\ell$ (and the fixed sequence $\vartheta$ and nets), such that
\begin{equation} \label{A_m-sum}
 A_mf \ = \ \sum_{i=1}^{n_m}f(\by^i)\,\psi_i, \qquad f \in C(\TTd).
\end{equation}
\end{theorem}

\begin{proof}
 By \eqref{g-gamma-def}, for $\by \in X_\gamma$, $g_\gamma(\by)$ is equal to $Q_{\cK_\gamma}f(\by)$ minus finitely many values $f_\bk(\by)$ with $|\bk|_1 \le m$. The latter are linear combinations of the values of $f$ on $\cG_m$, and by \eqref{filter}, $Q_{\cK_\gamma}f(\by)$ is a linear combination of the values of $f$ on $\cS_\gamma(\by)$. This proves the first claim.

 (i) By \eqref{filter} and \eqref{locality}, we have $\#\cS_\gamma(\by) \le 2^dJ_0^d$. Hence, by Lemma \ref{lemma:counting},
$$
 \#X_m
\ \le \
 \ell^d(m + 1)^{d-1}2^m + 2^dJ_0^d\,2^{(d-1)t_d}\ell^d\,2^m\sum_{\gamma \in \Gamma_m}2^{\zeta_\gamma}
\ \le \
 C(m + 1)^{d-1}2^m .
$$

 (ii) Let $\by \in X_\gamma$ and $\by' \in \cS_\gamma(\by)$, coming from the term $Q_\bj f(\by)$ in \eqref{filter}. In a coordinate $l$ with a tile $\tau_l$, we have $j_l \in \{l(\tau_l), c(\tau_l)\}$ and $j_l \le c(\tau_l) \le m$ by Lemma \ref{lemma:c-le-m}, and hence $y'_l \in h_{j_l}\ZZ \subset h_m\ZZ$ by \eqref{locality}. A block has a free coordinate only if it is a strip, say with the free coordinate $i$. Then $\cK^i = \{\beta_i + 1, \beta_i + 2, \ldots\}$, $(\bm_\gamma)_i = \beta_i$, and $j_i \in \{\beta_i, \infty\}$. If $j_i = \beta_i$, then $y'_i \in h_{\beta_i}\ZZ \subset h_m\ZZ$. If $j_i = \infty$, then $y'_i = y_i$. Since $\by = \varphi_D(\tilde\by)$ with $D \in \cD_{\bm_\gamma}$ and $\tilde\by \in P^{(i)}_{\eta_\gamma}$, whose $i$th coordinate belongs to $2^{-\eta_\gamma}\ZZ$, we have
$$
 y_i \ \in \ h_{\beta_i}2^{-\eta_\gamma}\ZZ \ = \ h_{(\bm_\gamma)_i + \eta_\gamma}\ZZ \ \subset \ h_m\ZZ
$$
by Lemma \ref{lemma:blocks}(iv).

 (iii) For $i = 1, \ldots, n_m$, choose a function $u_i \in C(\TTd)$ with $u_i(\by^i) = 1$ and $u_i(\by^{i'}) = 0$ for $i' \not= i$ (for instance, a piecewise linear hat function with a sufficiently small support), and put $\psi_i := A_mu_i$. For $f \in C(\TTd)$, the functions $f$ and $\sum_{i=1}^{n_m}f(\by^i)u_i$ coincide on $X_m$. Since $A_mf$ depends only on the values of $f$ on $X_m$, and $A_m$ is linear, we get
$$
 A_mf \ = \ A_m\Bigg(\sum_{i=1}^{n_m}f(\by^i)u_i\Bigg) \ = \ \sum_{i=1}^{n_m}f(\by^i)\,\psi_i .
$$
 For the same reason, $\psi_i$ does not depend on the choice of $u_i$: it is the image under $A_m$ of any continuous function which is equal to $1$ at $\by^i$ and to $0$ at the other nodes. We now show that $A_m$ maps $C(\TTd)$ into $V^{\rm SG}_m$. We have
$$
 Q^{\rm SG}_mf = \sum_{|\bk|_1 \le m}q_\bk(f) \in V^{\rm SG}_m,
$$ since $q_\bk(f) \in V_\bk$. For a block $\gamma \in \Gamma_m$, the range of $\tilde E_\gamma$ is {contained in} $V_{\bm_\gamma}$, and $\Delta_{\cN_\gamma}$ maps $V_{\bm_\gamma}$ into itself. Hence $\Delta_{\cN_\gamma}\tilde E_\gamma g_\gamma \in V_{\bm_\gamma} \subset V^{\rm SG}_m$, since $|\bm_\gamma|_1 \le m$ by Lemma \ref{lemma:blocks}(i).
\hfill
\end{proof}

 Theorem \ref{thm:nodes}(iii) shows that $A_m$ is a linear sampling algorithm of the form required in the definition \eqref{varrho_n} of the sampling widths. Note that the functions $\psi_i$ can be computed explicitly by the same three steps as $A_mf$, applied to the data vector $(f(\by^{i'}))_{i'=1}^{n_m}$ equal to the $i$th unit vector.

\begin{remark}
{\rm
(i) In a strip with the free coordinate $i$, the stencil terms with $j_i = \beta_i$ use the levels $\bj$ with
$$
 |\bj|_1 \ \le \ \beta_i + \sum_{l \in [d],\ l \ne i}c(\tau_l) \ = \ m,
$$
 and hence only nodes of $\cG_m$. Hence these terms cost no new nodes. Thus, a strip needs at most $2^{d-1}J_0^{d-1}$ new nodes per net point, all with the same $i$th coordinate as the net point, and a full block at most $2^dJ_0^d$ new nodes per net point.

 (ii) {Unlike the nodes of $\cG_m$, the new nodes may have level sums larger than $m$. They form a sparse subset of $h_m\ZZ^d \cap [0,1)^d$ outside $\cG_m$, of cardinality $O((m + 1)^{d-1}2^m)$ by Theorem \ref{thm:nodes}(i).}
}
\end{remark}

\section{Proof of the main results}
\label{sec:proof}

In this section, we prove Theorem \ref{thm:main} and Corollary \ref{cor:main}. We first derive the error formula.

\begin{lemma} \label{lemma:error-formula}
Let $1 < p < \infty$, $\max\{1/p, 1/2\} < r < \ell$ and $f \in W^r_p$. Then we have
\begin{equation} \label{error-formula}
 f - A_mf \ = \ R_{\Pi_{\rm near}}f - \sum_{\gamma \in \Gamma_m}\theta_\gamma\,\Delta_{\cN_\gamma}\big(\tilde E_\gamma - E_{\bm_\gamma}\big)g_\gamma .
\end{equation}
\end{lemma}

\begin{proof}
 Let $\gamma \in \Gamma_m$. Every $\bn \in \cN_\gamma$ satisfies $\bn \le \bm_\gamma$, hence $\Delta_{\cN_\gamma}E_{\bm_\gamma} = \Delta_{\cN_\gamma}$. By \eqref{g-gamma}, Lemma \ref{lemma:R_Pi} and the uniform convergence, we have
$$
\Delta_{\cN_\gamma}E_{\bm_\gamma}g_\gamma
\ = \
 \sum_{\bn \in \cN_\gamma}\ \sum_{\bk \in \cK_\gamma,\ |\bk|_1 > m}\Delta_\bn f_\bk
\ = \
\sum_{(\bn, \bk) \in \Pi}1_{\cN_\gamma}(\bn)\,1_{\cK_\gamma}(\bk)\,\Delta_\bn f_\bk .
$$
By Lemma \ref{lemma:covering}, we get
$$
 \sum_{\gamma \in \Gamma_m}\theta_\gamma\,\Delta_{\cN_\gamma}E_{\bm_\gamma}g_\gamma \ = \ R_{\Pi_{\rm far}}f .
$$
Moreover, by Lemma \ref{lemma:R_Pi},
$$
 f - Q^{\rm SG}_mf \ = \ R_\Pi f \ = \ R_{\Pi_{\rm far}}f + R_{\Pi_{\rm near}}f.
$$
Subtracting the last two equalities from \eqref{algorithm} proves \eqref{error-formula}.
\hfill
\end{proof}

\noindent
 {\it Proof of Theorem \ref{thm:main}.} Let $X_m$ and $A_m$ be defined as in Subsection \ref{subsec:filter}. The representation \eqref{A_m-form} of $A_m$ with the functions $\psi_i \in V^{\rm SG}_m$, the bound on the number of nodes and the inclusion $X_m \subset h_m\ZZ^d$ are proven in Theorem \ref{thm:nodes}. We now prove \eqref{main}. Let $1 < p < \infty$, $\max\{1/p, 1/2\} < r < \ell$ and $f \in W^r_p$. We fix a number $\sigma$ with
$$
\max\{1, 1/r\} \ < \ \sigma \ < \ \min\{p, 2\},
$$
 which is possible since $r > \max\{1/p, 1/2\}$ and $p > 1$. For a block $\gamma \in \Gamma_m$ and $\bx \in \TTd$, let
$$
 Z_\gamma(\bx) := \Bigg(\sum_{\bk \in \cK_\gamma,\ |\bk|_1 > m}\Big(2^{r|\bk|_1}\big(\cM|f_\bk|^\sigma(\bx)\big)^{1/\sigma}\Big)^2\Bigg)^{1/2},
$$
$$
Z(\bx) := \Bigg(\sum_{\bk \in \NN_0^d}\Big(2^{r|\bk|_1}\big(\cM|f_\bk|^\sigma(\bx)\big)^{1/\sigma}\Big)^2\Bigg)^{1/2}.
$$
By Lemma \ref{lemma:FS}, applied to $g_\bk := 2^{r|\bk|_1}f_\bk$, we have
\begin{equation} \label{Z-bound}
\|Z\|_p \ \le \ C_{p,r}\|f\|_{p,r} .
\end{equation}

 {\it Step 1: the near pairs.} By Lemma \ref{lemma:far-near}(ii) with $\kappa = 2d - 1$, every $(\bn, \bk) \in \Pi_{\rm near}$ satisfies $|\bk - \bn|_1 < 2d(|\bk|_1 - m)$. Hence, by Lemma \ref{lemma:near},
$$
 \|R_{\Pi_{\rm near}}f\|_p \ \le \ C_p\,2^{-rm}\|f\|_{p,r} .
$$

 {\it Step 2: one block.} Let $\gamma \in \Gamma_m$. Since $\tilde E_\gamma$ and $E_{\bm_\gamma}$ are bounded on $C(\TTd)$, and the series \eqref{g-gamma} converges uniformly, $\tilde E_\gamma - E_{\bm_\gamma}$ may be applied termwise. Let $\bk \in \cK_\gamma$ with $|\bk|_1 = m + j$, $j \in \NN$. Then $f_\bk \in V_\bk$, $\bm_\gamma \le \bk$ by Lemma \ref{lemma:blocks}(i), and
$$
|\bk|_1 - |\bm_\gamma|_1 - \eta_\gamma \ = \ j - \zeta_\gamma .
$$
By Theorem \ref{thm:Etilde}, Lemma \ref{lemma:blocks}(ii) and the Cauchy--Schwarz inequality, we obtain
$$
\begin{aligned}
\big|(\tilde E_\gamma - E_{\bm_\gamma})g_\gamma(\bx)\big|
& \ \le \
 C\sum_{j=1}^\infty\chi_\sigma(j - \zeta_\gamma)\sum_{\bk \in \cK_\gamma,\ |\bk|_1 = m + j}\big(\cM|f_\bk|^\sigma(\bx)\big)^{1/\sigma}
\\
& \ \le \
 C\,2^{-rm}\mu_\gamma^{1/2}Z_\gamma(\bx)\sum_{j=1}^\infty\chi_\sigma(j - \zeta_\gamma)2^{-rj}.
\end{aligned}
$$
We estimate the last sum. For the unresolved pieces $j > \zeta_\gamma$, we substitute $j = \zeta_\gamma + s$ and obtain
$$
\sum_{j = \zeta_\gamma + 1}^\infty 2^{(j - \zeta_\gamma)/\sigma}2^{-rj}
\ = \
2^{-r\zeta_\gamma}\sum_{s=1}^\infty2^{-(r - 1/\sigma)s}
\ \le \
C_{r,\sigma}2^{-r\zeta_\gamma},
$$
since $r > 1/\sigma$. The new sum over the resolved pieces $1 \le j \le \zeta_\gamma$ is
$$
\sum_{j=1}^{\zeta_\gamma}(1 + \zeta_\gamma - j)^{d-1}\,2^{-(\zeta_\gamma - j)}2^{-rj}
\ \le \
(1 + \zeta_\gamma)^d\,2^{-\min\{r,1\}\zeta_\gamma},
$$
since every term satisfies
$$
2^{-(\zeta_\gamma - j)}2^{-rj} \ \le \ 2^{-\min\{r,1\}\zeta_\gamma}, \quad 1 \le j \le \zeta_\gamma .
$$
Hence,
\begin{equation} \label{one-block}
\big|(\tilde E_\gamma - E_{\bm_\gamma})g_\gamma(\bx)\big|
\ \le \
 C_{p,r}\,2^{-rm}\omega_\gamma\,Z_\gamma(\bx),
\qquad
\omega_\gamma := \mu_\gamma^{1/2}(1 + \zeta_\gamma)^d\,2^{-\min\{r,1\}\zeta_\gamma}.
\end{equation}
Since $\mu_\gamma$ and $\zeta_\gamma$ are constant on every family $F$, so is $\omega_\gamma$, and we denote it by $\omega_F$.

{\it Step 3: one family.} Let $F \in \mathfrak F$. By Lemma \ref{lemma:blocks}(iii), every $\bn$ belongs to at most $(2\kappa)^d$ of the sets $\cN_\gamma$, $\gamma \in F$. Hence, by Lemma \ref{lemma:family} with $s = (2\kappa)^d$ and \eqref{one-block}, we get
$$
\begin{aligned}
\Bigg\|\sum_{\gamma \in F}\theta_\gamma\Delta_{\cN_\gamma}\big(\tilde E_\gamma - E_{\bm_\gamma}\big)g_\gamma\Bigg\|_p
& \ \le \
C_p\Bigg\|\Bigg(\sum_{\gamma \in F}\big|(\tilde E_\gamma - E_{\bm_\gamma})g_\gamma\big|^2\Bigg)^{1/2}\Bigg\|_p
\\
& \ \le \
 C_{p,r}\,2^{-rm}\omega_F\Bigg\|\Bigg(\sum_{\gamma \in F}Z_\gamma^2\Bigg)^{1/2}\Bigg\|_p .
\end{aligned}
$$
Since every $\bk$ belongs to at most $(2\kappa)^d$ of the sets $\cK_\gamma$, $\gamma \in F$, we have pointwise
$$
\sum_{\gamma \in F}Z_\gamma^2 \ \le \ (2\kappa)^dZ^2 .
$$
  Together with \eqref{Z-bound}, this shows that the family $F$ contributes at most $C_{p,r}2^{-rm}\omega_F\|f\|_{p,r}$.

{\it Step 4: all families.} By Lemma \ref{lemma:family-sum} with $\alpha = \min\{r, 1\} > 1/2$, we have
\begin{equation} \label{family-sum}
\sum_{F \in \mathfrak F}\omega_F \ \le \ C_r \ < \ \infty .
\end{equation}

{\it Step 5: conclusion.} By the triangle inequality over the families, Step 3 and \eqref{family-sum}, we obtain
$$
 \Bigg\|\sum_{\gamma \in \Gamma_m}\theta_\gamma\Delta_{\cN_\gamma}\big(\tilde E_\gamma - E_{\bm_\gamma}\big)g_\gamma\Bigg\|_p
\ \le \
 C_{p,r}\,2^{-rm}\|f\|_{p,r}\sum_{F \in \mathfrak F}\omega_F
\ \le \
 C_{p,r}\,2^{-rm}\|f\|_{p,r} .
$$
 Note that this bound does not depend on $m$, although the number of families does. From Lemma~\ref{lemma:error-formula}, Step 1, the last inequality and Lemma \ref{lemma:Dung18}, we obtain \eqref{main}.
\hfill $\Box$

\noindent
 {\it Proof of Corollary \ref{cor:main}.} Let $1 < p < \infty$ and $r > \max\{1/p, 1/2\}$, and choose an even $\ell > r$. Let $C$ be the constant of Theorem \ref{thm:main}, and let $n \ge \max\{C, 2\}$. Choose the largest $m \in \NN_0$ with $C(m + 1)^{d-1}2^m \le n$. By maximality, $n < C(m + 2)^{d-1}2^{m+1}$, and hence
$$
 2^m \asymp n(\log n)^{-(d-1)}.
$$
 By Theorem \ref{thm:main},
 $$
  A_mf = \sum_{i=1}^{n_m}f(\by^i)\psi_i,
 $$
  with
  $$n_m \le C(m + 1)^{d-1}2^m \le n$$
    and $\psi_i \in L_p(\TTd)$. Putting $\by^i := \by^1$ and $\psi_i := 0$ for $n_m < i \le n$, we see that $A_m$ is admissible in the definition \eqref{varrho_n} with $n$ points, and hence,
$$
 \varrho_n(\bW^r_p, L_p)
\ \le \
 \sup_{f \in \bW^r_p}\|f - A_mf\|_p
\ \le \
 C_{p,r}2^{-rm}
\ \asymp \
 n^{-r}(\log n)^{(d-1)r} .
$$
 (For the {finitely many} $n$ with $2 \le n < \max\{C, 2\}$, the upper bound follows by taking $A=0$ and using the continuous embedding $W^r_p\hookrightarrow L_p$.)

 {The lower bound is the lower bound in \eqref{known}. Every  sampling algorithm $$\sum_{i=1}^nf(\by^i)\psi_i$$
 maps into the linear span of $\psi_1, \ldots, \psi_n$, whose dimension is at most $n$. Hence, $\varrho_n(\bW^r_p, L_p)$ is bounded below by the Kolmogorov width $d_n(\bW^r_p, L_p)$, and also by the linear width $\lambda_n(\bW^r_p, L_p)$ (see \cite[(4.1.1)]{DTU18B}). For $1 < p < \infty$ and $r > 0$, both widths are of order $n^{-r}(\log n)^{(d-1)r}$, see \cite[Theorems 4.3.1 and 4.5.1]{DTU18B}.}
\hfill $\Box$

\section{Concluding remarks}
\label{sec:remarks}

(i) The only place where the extension from $r < 1$ to $r < \ell$ costs something in the error analysis is Step 2 of the proof of Theorem \ref{thm:main}. The quadrature rules are no longer exact on the resolved pieces, and the factor $2^{-r\zeta_\gamma}$ becomes
$$
(1 + \zeta_\gamma)^d\,2^{-\min\{r,1\}\zeta_\gamma}.
$$
  { After multiplication by the factor $\mu_\gamma^{1/2}$, the bound remains summable over the families by Lemma \ref{lemma:family-sum}, since $\min\{r,1\}>1/2$.} Hence, the over-resolutions $\zeta_\gamma$ do not depend on $r$, and the number of nodes has the same order $(m + 1)^{d-1}2^m$ as the sparse grid.

(ii) The balance between the cost and the error in $d$ variables is explained in Remark \ref{rem:balance}. { The key point is to omit the same coordinate $i_*(\gamma)$ in the multiplicity bound and in counting the blocks of a family. The resulting common parameter $u_\gamma$ leads to the unified allocation \eqref{block-complexity}.}

(iii) One may replace the quasi-interpolation operators $Q_k$ by the local B-spline interpolation operators of \cite[Section 2.2]{Dung26b}. Then the sparse grid operator interpolates $f$ on the sparse grid, and the stencil terms in the free coordinates of the strips vanish. This would require the counterpart of Lemma \ref{lemma:Dung18} for these operators, which is not proved here; we expect that it can be obtained by an adaptation of the proof in \cite{Dung18}. This possible extension would not change the orders of the number of nodes and of the error proved here; it may only reduce the number of nodes by a constant factor.

 (iv) For $d\ge 2$, Corollary~\ref{cor:main} also gives the exact order $n^{-r}(\log n)^{(d-1)r}$ of $\varrho_n(\bW^r_p,L_q)$ in the endpoint cases $1<p<\infty$, $q=1$, $r>\max\{1/p,1/2\}$, and $p=\infty$, $1\le q<\infty$, $r>1/2$. Indeed, in the first case, $\|\cdot\|_1\le\|\cdot\|_p$ implies $\varrho_n(\bW^r_p,L_1)\le\varrho_n(\bW^r_p,L_p)$. In the second case, choose $s=\max\{2,q\}$. By the convolution definition of $\bW^r_p$ and the norm inequality on $\TTd$, we have $\bW^r_\infty\subseteq\bW^r_s$ and $\|\cdot\|_q\le\|\cdot\|_s$. Hence $\varrho_n(\bW^r_\infty,L_q)\le\varrho_n(\bW^r_s,L_s)$. The matching lower bounds follow from $\varrho_n\ge d_n$ and \cite[Theorems 4.3.7 and 4.3.6, respectively]{DTU18B}. The question of the exact order of $\varrho_n(\bW^r_p,L_p)$ remains open for $p=1$ and $p=\infty$, and for small smoothness $1/p<r\le1/2$, $2<p<\infty$.

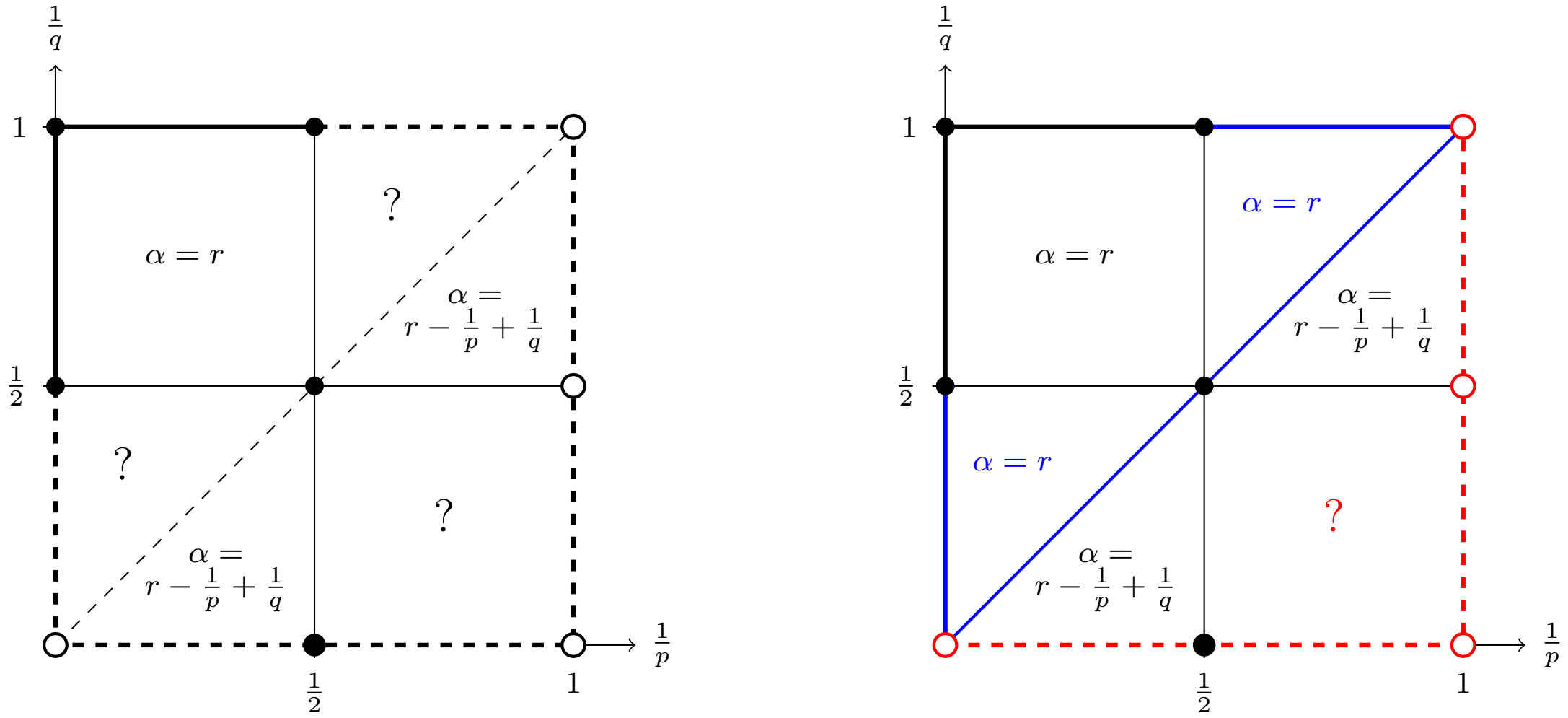
\begin{figure}[H]
\centering
% Coordinates are (1/p,1/q). Thick solid/dashed edges indicate known/open orders.
\newcommand{\samplingaxes}{%
  \draw[->] (1,0) -- (1.12,0) node[right] {$\frac1p$};
  \draw[->] (0,1) -- (0,1.12) node[above] {$\frac1q$};
  \draw (0.5,0) -- (0.5,-0.025) node[below] {$\frac12$};
  \draw (1,0) -- (1,-0.025) node[below] {$1$};
  \draw (0,0.5) -- (-0.025,0.5) node[left] {$\frac12$};
  \draw (0,1) -- (-0.025,1) node[left] {$1$};
  % All four half-segments of the internal cross have known orders.
  \draw (0,0.5) -- (1,0.5);
  \draw (0.5,0) -- (0.5,1);
  \draw[very thick] (0,0.5) -- (0,1) -- (0.5,1);
  \node at (0.25,0.75) {$\alpha=r$};
  \node[align=center] at (0.31,0.125) {$\alpha=$\\[-1pt]$r-\frac1p+\frac1q$};
  \node[align=center] at (0.81,0.625) {$\alpha=$\\[-1pt]$r-\frac1p+\frac1q$};
}
\newcommand{\samplingknownpoints}{%
  \fill (0,1) circle (0.018);
  \fill (0,0.5) circle (0.018);
  \fill (0.5,1) circle (0.018);
  \fill (0.5,0.5) circle (0.018);
  \fill (0.5,0) circle (0.022);
}
\newcommand{\samplingopenpoints}[1]{%
  \foreach \x/\y in {0/0,1/0,1/0.5,1/1}
    \draw[#1,fill=white,thick] (\x,\y) circle (0.022);
}
\begin{minipage}[t]{0.49\textwidth}
\centering
\begin{tikzpicture}[scale=4.75,every node/.style={font=\scriptsize}]
  \samplingaxes
  \draw[very thick,dashed] (0,0.5) -- (0,0) -- (1,0) -- (1,1) -- (0.5,1);
  \draw[dashed] (0,0) -- (0.5,0.5) -- (1,1);
  \node at (0.13,0.35) {\large $?$};
  \node at (0.65,0.85) {\large $?$};
  \node at (0.75,0.25) {\large $?$};
  \samplingknownpoints
  \samplingopenpoints{black}
\end{tikzpicture}

(a) Before this paper
\end{minipage}
\hfill
\begin{minipage}[t]{0.49\textwidth}
\centering
\begin{tikzpicture}[scale=4.75,every node/.style={font=\scriptsize}]
  \samplingaxes
  \draw[blue,very thick] (0,0) -- (0,0.5);
  \draw[blue,very thick] (0.5,1) -- (1,1);
  \draw[blue,thick] (0,0) -- (0.5,0.5) -- (1,1);
  \draw[red,very thick,dashed] (0,0) -- (1,0) -- (1,1);
  \node[blue] at (0.13,0.35) {$\alpha=r$};
  \node[blue] at (0.65,0.85) {$\alpha=r$};
  \node[red] at (0.75,0.25) {\large $?$};
  \samplingknownpoints
  \samplingopenpoints{red}
\end{tikzpicture}

(b) With this paper: new in blue, open in red
\end{minipage}
\caption{The exact order of $\varrho_n(\bW^r_p,L_q)$, $d\ge2$, in the coordinates $(1/p,1/q)$, cf.\ \cite[Figure 5.2]{DTU18B}. In the labeled regions the order is $((\log n)^{d-1}/n)^\alpha$. The smoothness conditions are $r>\max\{1/p,1/2\}$ for $p\ge q$ and $r>1/p$ for $p<q$. Solid lines and filled points indicate known orders; dashed lines, hollow points and question marks indicate open cases. The rectangle $2\le p\le\infty$, $1\le q\le2$ follows from \cite{DKU2023} by embeddings and the lower bounds in \cite[Theorems 4.3.1, 4.3.6, 4.3.7]{DTU18B}. The black point $(1/2,0)$ has the distinct order in \eqref{known-varrho-2infty}. In (b), new orders in the full stated range are blue and open cases are red. Special cases in smaller ranges (e.g., \cite{KNU26}) are not distinguished.}
\label{fig:sampling-orders}
\end{figure}

(v) It is now known that for $1<p\le\infty$, $1\le q<\infty$ and $d\ge2$,
\begin{equation} \label{known-varrho}
 	\varrho_n(\bW^r_p,L_q)
	\ \asymp \
	\begin{cases}
 		n^{-r}(\log n)^{(d-1)r}
		& \text{if } p\ge q, \ r>\max\{1/p,1/2\}, \\
 		n^{-r+1/p-1/q}(\log n)^{(d-1)(r-1/p+1/q)}
		& \text{if } p<q \le 2, \ r> 1/p,
		\\
 		n^{-r+1/p-1/q}(\log n)^{(d-1)(r-1/p+1/q)}
		& \text{if } 2 \le p < q, \ r> 1/p,
	\end{cases}
\end{equation}
and
\begin{equation} \label{known-varrho-2infty}
 	\varrho_n(\bW^r_2,L_\infty)
	\ \asymp \
 		n^{-(r-1/2)}(\log n)^{(d-1)r}
		\ \ \text{if }  \ \ r>1/2.
\end{equation}
For $1<p,q<\infty$ and $p\ge q$, the upper bound in \eqref{known-varrho} follows from Corollary~\ref{cor:main} and $\|\cdot\|_q\le\|\cdot\|_p$; the lower bound follows from $\varrho_n(\bW^r_p,L_q)\ge\lambda_n(\bW^r_p,L_q)$ and \cite[Theorem 4.5.1]{DTU18B}. The endpoint cases $q=1$ and $p=\infty$ with $q<\infty$ are proved in (iv). The remaining cases in \eqref{known-varrho} and \eqref{known-varrho-2infty} are in \cite[Theorem 5.4.1]{DTU18B}. Figure~\ref{fig:sampling-orders} summarizes the known orders and the remaining open cases.

\pagebreak[3]

	{\bf Acknowledgments:}
	This work is funded by the Vietnam National Foundation for Science and Technology Development (NAFOSTED)  under the Vietnamese--Swiss Joint Research Project, Grant No. IZVSZ2\_229568.
	A part of this work was done when  the author was working at the Vietnam Institute for Advanced Study in Mathematics (VIASM). He would like to thank  the VIASM  for providing a fruitful research environment and working conditions.
	
	During the preparation of this work, the author made limited use of Claude (Anthropic) and ChatGPT (OpenAI) for editorial assistance, LaTeX preparation, and supplementary checking of proofs and citations. All mathematical results, arguments, and conclusions were developed by the author, who takes full responsibility for the content of the published article.

\appendix

\section{Proofs of the combinatorial lemmas}
\label{sec:appendix}

 In this appendix, we prove Lemmas \ref{lemma:tiles}, \ref{lemma:far-near}, \ref{lemma:c-le-m}, \ref{lemma:covering}, \ref{lemma:blocks}, \ref{lemma:counting} and \ref{lemma:family-sum}.

\noindent
{\it Proof of Lemma \ref{lemma:tiles}.} If there is no $j$ with $\lfloor k/2^j\rfloor - \lfloor n/2^j\rfloor \ge \kappa$, then $k - n \le \kappa - 1$, $H = 1$ and $\tau = (\{n\}, \{k\})$; we call this the first case. Otherwise, $\nu - \mu \ge \kappa$, and by the maximality of $j^*$, $\lfloor\nu/2\rfloor - \lfloor\mu/2\rfloor \le \kappa - 1$, hence $\nu - \mu \le 2\kappa - 1$; we call this the second case.

(i) In the second case, for $(n', k') \in J \times I$ and $j \ge j^*$, the numbers $\lfloor n'/2^j\rfloor$ and $\lfloor k'/2^j\rfloor$ coincide with $\lfloor n/2^j\rfloor$ and $\lfloor k/2^j\rfloor$. Hence $j^*$ is also the largest qualifying $j$ for $(n', k')$, $n' \le k'$, and $(n', k')$ has the tile $\tau$. In the first case $J \times I = \{(n, k)\}$. Hence the sets $J \times I$ of different tiles are disjoint, and they cover $\{n \le k\}$.

 (ii) In the first case, $0 \le k - n \le \kappa - 1$, $H = 1$, $c'(\tau) = n \le k = l(\tau) + 1$ and $c(\tau) - l'(\tau) = k - n + 1 \le \kappa$. In the second case,
$$
(\nu - \mu - 1)H + 1 \ \le \ k - n \ \le \ (\nu - \mu + 1)H - 1,
$$
which gives
$$
(\kappa - 1)(H - 1) \ < \ (\kappa - 1)H + 1 \ \le \ k - n \ \le \ 2\kappa H - 1.
$$
Moreover,
$$
 c'(\tau) \ = \ (\mu + 1)H - 1 \ < \ \nu H - 1 \ = \ l(\tau),
\qquad
 c(\tau) - l'(\tau) \ = \ (\nu - \mu + 1)H \ \le \ 2\kappa H .
$$

(iii) Let $I$ have length $H$ and $\min I = \nu H$. The tiles $(J, I)$ of the second case have $\nu - \mu \in \{\kappa, \ldots, 2\kappa - 1\}$, which gives at most $\kappa$ tiles. If $H = 1$, there are at most $\kappa$ further tiles $(\{n\}, I)$ of the first case. The argument for $J$ is symmetric.
\hfill $\Box$

\noindent
{\it Proof of Lemma \ref{lemma:far-near}.} (i) If $(\bn, \bk) \in \Pi_i$, then $n_j \le k_j \le c_j$ for $j \ne i$, and hence
$$
 |\bn|_1 \ \le \ n_i + \sum_{j \in [d],\ j \ne i}c_j \ \le \ m .
$$

 (ii) Put $m' := |\bk|_1 - m \ge 1$ and $\bl := \bk - \bn \in \NN_0^d$. By \eqref{c-bound}, $c_j \le k_j + l_j/(\kappa - 1)$. Since $(\bn, \bk) \notin \Pi_i$, we get for every $i \in [d]$,
$$
 m \ < \ n_i + \sum_{j \in [d],\ j \ne i}c_j \ \le \ n_i + \sum_{j \in [d],\ j \ne i}k_j + \frac{1}{\kappa - 1}\sum_{j \in [d],\ j \ne i}l_j
 \ = \ m + m' - l_i + \frac{|\bl|_1 - l_i}{\kappa - 1} .
$$
Hence
$$
 \frac{\kappa}{\kappa - 1}\,l_i \ < \ m' + \frac{|\bl|_1}{\kappa - 1}, \quad i \in [d].
$$
Summing over $i \in [d]$, we obtain
$$
 |\bl|_1\,\frac{\kappa}{\kappa - 1} \ < \ d\,m' + \frac{d\,|\bl|_1}{\kappa - 1},
\qquad\text{i.e.,}\qquad
 |\bl|_1\,\frac{\kappa - d}{\kappa - 1} \ < \ d\,m' .
$$
Since $|\bl|_1 = |\bk - \bn|_1$, this proves (ii).
For $\kappa = 2d - 1$, we have $(\kappa - 1)/(\kappa - d) = 2$.
\hfill $\Box$

\noindent
 {\it Proof of Lemma \ref{lemma:c-le-m}.} For a strip with the free coordinate $i$, $\cN^i \not= \emptyset$ implies $\beta_i \ge 0$, i.e.,
$$
 \sum_{j \in [d],\ j \ne i}c(\tau_j) \ \le \ m .
$$
 For a full block and $j \in [d]$, choose $i \in S$ with $i \ne j$; then $\cN^i \not= \emptyset$ implies $\beta_i \ge 0$, and hence $c(\tau_j) \le m$.
\hfill $\Box$

\noindent
{\it Proof of Lemma \ref{lemma:covering}.} Fix $(\bn, \bk) \in \Pi$, and let $\tau_j$ be the tile of $(n_j, k_j)$ and $c_j := c(\tau_j)$. If $\bn \in \cN_\gamma$ and $\bk \in \cK_\gamma$ for a block $\gamma$ with a tile $\tau$ in the coordinate $j$, then $n_j \in J(\tau)$ and $k_j \in I(\tau)$, and hence $\tau = \tau_j$ by Lemma \ref{lemma:tiles}(i). Therefore, for every nonempty $S \subset [d]$, at most one block $\gamma_S$ with the set $S$ contains $(\bn, \bk)$, namely the block with the tiles $\tau_j$, $j \in T$.

Let $S = \{i\}$. The conditions $n_j \in J(\tau_j)$ and $k_j \in I(\tau_j)$, $j \ne i$, hold. The condition
$$
 k_i \ > \ \beta_i \ = \ m - \sum_{j \in [d],\ j \ne i}c_j
$$
 holds, since $|\bk|_1 > m$ and $k_j \le c_j$. Hence, $\gamma_S$ contains $(\bn, \bk)$ if and only if $n_i \le \beta_i$, i.e., $(\bn, \bk) \in \Pi_i$.

Let $\#S \ge 2$. Then $\bk \in \cK_{\gamma_S} = I(\tau_1) \times \cdots \times I(\tau_d)$, and $\bn \in \cN_{\gamma_S}$ if and only if $n_i \le \beta_i$ for all $i \in S$, i.e.,
$$
(\bn, \bk) \ \in \ \bigcap_{i \in S}\Pi_i .
$$

 In both cases, if $\gamma_S$ contains $(\bn, \bk)$, then $\gamma_S \in \Gamma_m$, since $\bn \in \cN_{\gamma_S}$ and $|\bk|_1 > m$. Hence, by the inclusion--exclusion principle,
$$
 \sum_{\gamma \in \Gamma_m}\theta_\gamma\,1_{\cN_\gamma}(\bn)\,1_{\cK_\gamma}(\bk)
\ = \
\sum_{S \subset [d],\ S \not= \emptyset}(-1)^{\#S + 1}\,1_{\bigcap_{i \in S}\Pi_i}(\bn, \bk)
\ = \
1_{\bigcup_{i \in [d]}\Pi_i}(\bn, \bk).
$$
\hfill $\Box$

\noindent
{\it Proof of Lemma \ref{lemma:blocks}.} (i) The inequality $\bn \le \bm_\gamma$ holds by definition. In a coordinate $j$ with a tile, by Lemma \ref{lemma:tiles}(ii),
 $$(\bm_\gamma)_j \le c'(\tau_j) \le l(\tau_j) + 1 \le k_j.$$
 In a free coordinate $i$, $(\bm_\gamma)_i = \beta_i < k_i$. For a strip with the free coordinate $i$, we have
$$
 |\bm_\gamma|_1 \ = \ \beta_i + \sum_{j \in [d],\ j \ne i}c'(\tau_j) \ = \ m - \sum_{j \in [d],\ j \ne i}\big(c(\tau_j) - c'(\tau_j)\big) \ \le \ m .
$$
For a full block, choose $i \in S$. Then
$$
 (\bm_\gamma)_i \ \le \ \beta_i \ = \ m - \sum_{j \in [d],\ j \ne i}c(\tau_j),
\qquad
(\bm_\gamma)_j \ \le \ c'(\tau_j) \ \le \ c(\tau_j), \quad j \ne i,
$$
 and hence $|\bm_\gamma|_1 \le m$.

 { (ii) Fix the coordinates $k_j$ with $j\ne i_*(\gamma)$. In either a strip or a full block, these coordinates have at most
$$
\prod_{j\in T\setminus\{i_*(\gamma)\}}2^{s_j}=2^{u_\gamma}=\mu_\gamma
$$
possible combinations, and on the level $|\bk|_1=m'$ they determine the remaining coordinate $k_{i_*(\gamma)}$.}

(iii) Let $j$ be a coordinate with a tile. If $\bn \in \cN_\gamma$, then $n_j \in J(\tau_j)$, and $J(\tau_j)$ is the unique dyadic set of the given length $2^{s_j}$ containing $n_j$. By Lemma \ref{lemma:tiles}(iii), it is the set $J$ of at most $2\kappa$ tiles. Since a block of a family is determined by its tiles, $\bn$ belongs to at most $(2\kappa)^{\#T} \le (2\kappa)^d$ sets $\cN_\gamma$. The same argument with the sets $I(\tau_j)$ applies to $\bk$.

(iv) We have $(\bm_\gamma)_i = \beta_i$ and
$$
|\bm_\gamma|_1 \ = \ \beta_i + \sum_{j \in [d],\ j \ne i}c'(\tau_j),
$$
and hence
$$
 (\bm_\gamma)_i + \eta_\gamma \ = \ m + \zeta_\gamma - \sum_{j \in [d],\ j \ne i}c'(\tau_j) .
$$
By Lemma \ref{lemma:tiles}, for $j \ne i$,
$$
 c'(\tau_j) \ = \ \max J(\tau_j) \ \ge \ 2^{s_j} - 1 \ \ge \ s_j, 
$$
and hence
$$
\sum_{j \in [d],\ j \ne i}c'(\tau_j)\ge u_\gamma\ge\zeta_\gamma.
$$

\hfill $\Box$

\noindent
{
{\it Proof of Lemma \ref{lemma:counting}.}
(i) For a family $F$ of strips, fix the free coordinate $i_*$ and the tile exponents $s_j$, $j\ne i_*$. By Lemma \ref{lemma:c-le-m} and \eqref{tiles-count},
$$
\#F\le \prod_{j\ne i_*}2\kappa(m+1)2^{-s_j}
\le C_d(m+1)^{d-1}2^{-u_F}.
$$
For a family $F$ of full blocks, fix $S$ and the exponents $s_j$, $j\in[d]$, and put $i_*:=i_*(\gamma)$, which is determined by these data. For $\gamma\in F$, the conditions $\cK_\gamma\cap\{\bk:|\bk|_1>m\}\ne\emptyset$ and $\cN^{i_*}\ne\emptyset$ imply, respectively, $\sum_j c(\tau_j)>m$ and $l'(\tau_{i_*})+1\le \beta_{i_*}$. Hence, by Lemma \ref{lemma:tiles}(ii),
$$
m<\sum_{j=1}^dc(\tau_j)
\le m+c(\tau_{i_*})-l'(\tau_{i_*})-1
\le m+2\kappa\,2^{s_{i_*}}-1.
$$
For fixed tiles $\tau_j$, $j\ne i_*$, the admissible values of $c(\tau_{i_*})+1$ lie in an interval of length $2\kappa\,2^{s_{i_*}}$ and are multiples of $2^{s_{i_*}}$. Thus there are at most $2\kappa$ choices for $I(\tau_{i_*})$, each of which belongs to at most $2\kappa$ tiles. By \eqref{tiles-count},
$$
\#F\le (2\kappa)^2\prod_{j\ne i_*}2\kappa(m+1)2^{-s_j}
\le C_d(m+1)^{d-1}2^{-u_F}.
$$

For the second inequality in \eqref{family-count}, fix $u\in\NN_0$. For strips, the choice of the free coordinate and the $d-1$ tile exponents with sum $u$ gives at most $d\binom{u+d-2}{d-2}$ families. For full blocks, fix $S$ and $i_*\in S$. There are $\binom{u+d-2}{d-2}$ possible vectors $(s_j)_{j\ne i_*}$ with sum $u$, and since $i_*$ has the smallest exponent in $S$ and $\#S\ge2$,
$$
0\le s_{i_*}\le \min_{j\in S\setminus\{i_*\}}s_j\le u.
$$
Thus, up to a factor depending only on $d$, the number of full-block families with $u_F=u$ is at most $(u+1)\binom{u+d-2}{d-2}$. This proves (i).

(ii) Using (i) and \eqref{block-complexity}, we obtain
$$
\begin{aligned}
\sum_{\gamma\in\Gamma_m}2^{\zeta_\gamma}
&=\sum_{F\in\mathfrak F}\#F\,2^{\zeta_F}
\le C_d(m+1)^{d-1}\sum_{F\in\mathfrak F}2^{\zeta_F-u_F}\\
&\le C_d(m+1)^{d-1}\sum_{u=0}^\infty(1+u)^{d-1}2^{-\lfloor\sqrt u\rfloor}
\le C_d'(m+1)^{d-1},
\end{aligned}
$$
since the series converges (group the terms with $v^2\le u<(v+1)^2$, $v\in\NN_0$).
\hfill $\Box$
}

\noindent
{
{\it Proof of Lemma \ref{lemma:family-sum}.}
Since $u_F-\sqrt{u_F}\le\zeta_F\le u_F$ and $\mu_F=2^{u_F}$, we have
$$
\mu_F^{1/2}(1+\zeta_F)^d2^{-\alpha\zeta_F}
\le (1+u_F)^d2^{-(\alpha-1/2)u_F+\alpha\sqrt{u_F}}.
$$
By \eqref{family-count},
$$
\sum_{F\in\mathfrak F}\mu_F^{1/2}(1+\zeta_F)^d2^{-\alpha\zeta_F}
\le C_d\sum_{u=0}^\infty(1+u)^{2d-1}2^{-(\alpha-1/2)u+\alpha\sqrt u}
\le C_{d,\alpha},
$$
since $\alpha>1/2$.
\hfill $\Box$
}

\section{List of notation}
\label{sec:notation}

{\footnotesize
\begin{longtable}{>{\raggedright\arraybackslash}p{0.24\textwidth}>{\raggedright\arraybackslash}p{0.54\textwidth}>{\raggedright\arraybackslash}p{0.14\textwidth}}
\caption{Main notation.}\label{table:notation}\\
\toprule
Symbol & Meaning & Where \\
\midrule
\endfirsthead
\multicolumn{3}{l}{\it Table \ref{table:notation} (continued)}\\
\toprule
Symbol & Meaning & Where \\
\midrule
\endhead
\bottomrule
\endlastfoot
\multicolumn{3}{l}{\it General}\\*
$\NN_0$, $[d]$, $|\bx|_1$, $\bx \le \bx'$ & $\{0, 1, \ldots\}$, $\{1, \ldots, d\}$, $\sum_i|x_i|$, coordinatewise order & Sec.~\ref{Preliminaries}\\
$\#Y$, $|\Omega|$ & cardinality of a finite set, Lebesgue measure & Sec.~\ref{Preliminaries}\\
$\int_\Omega g$ & $\int_\Omega g(\bx)\,\rd\bx$ & Sec.~\ref{Preliminaries}\\
$\bx$ / $\by$ / $\bz$ & point of $\TTd$ or $\RRd$ / node / variable of integration & Sec.~\ref{Preliminaries}\\
$C$, $C_p$, $C_{p,r}$; $\lesssim$, $\asymp$ & constants (see Section \ref{Preliminaries}); inequality and equivalence up to constants & Sec.~\ref{Preliminaries}\\
$\TT$, $\TTd$ & torus $[0,1)$ and $[0,1)^d$ with distances modulo $1$ & Sec.~\ref{Introduction}\\
$L_p(\TTd)$, $\|\cdot\|_p$, $C(\TTd)$ & Lebesgue space and its norm, continuous functions on $\TTd$ & Sec.~\ref{Introduction}\\
{ $\varrho_n(\bW, L_p)$} & { sampling widths} & { \eqref{varrho_n}}\\
{ $\lambda_n(\bW, L_p)$} & { linear widths} & { Sec.~\ref{sec:proof}}\\
{ $X_m$, $n_m:=\#X_m$, $h_m$} & { nodes of $A_m$, their number, mesh size $\ell^{-1}2^{-m}$} & { Thm.~\ref{thm:main}}\\
{ $m$, $n$} & { algorithm level, sampling budget in width estimates} & { Thm.~\ref{thm:main}, Cor.~\ref{cor:main}}\\
$\bk$ / $\bn$ / $\bm$ & sampling level / projection level / shape of a projection & Sec.~\ref{sec:Lp}\\
\midrule
\multicolumn{3}{l}{\it Function spaces and splines (Section \ref{Preliminaries})}\\*
$F_r$ & univariate and multivariate Bernoulli kernels & Sec.~\ref{Preliminaries}\\
$W^r_p$, $\|f\|_{W^r_p}$, $\bW^r_p$ & Sobolev space of mixed smoothness, its norm, its unit ball & Sec.~\ref{Preliminaries}\\
$\|f\|_{p,r}$ & Littlewood--Paley-type norm of the B-spline representation & Lemma \ref{lemma:Dung18}\\
$\ell$, $M$ & even order of the splines, cardinal B-spline of order $\ell$ & Sec.~\ref{Preliminaries}\\
$h_k$, $L_k$ & $h_k = \ell^{-1}2^{-k}$, $L_k = \ell2^k$ & Sec.~\ref{Preliminaries}\\
$N_{k,s}$, $N_{\bk,\bs}$, $\cI(\bk)$ & periodic B-splines, tensor product B-splines, their index set & Sec.~\ref{Preliminaries}\\
{ $V_k$, $V_\bk$} & { univariate and tensor product spline spaces} & { Sec.~\ref{Preliminaries}}\\
{ $\cD_\bk$} & { set of boxes $D=D_1\times\cdots\times D_d$, where $D_i$ is a cell of level $k_i$; $|D|=\ell^{-d}2^{-|\bk|_1}$} & { Sec.~\ref{Preliminaries}}\\
$\vartheta$, $\mu_0$ & fixed sequence defining the quasi-interpolation, its half-length & Sec.~\ref{Preliminaries}\\
{ $Q_k$, $Q_\bk$, $q_\bk$, $J_0$} & { quasi-interpolation operators, their increments, size of the stencil} & { \eqref{Q_k}, \eqref{locality}}\\
$E_k$, $E_\bm$, $\Delta_\bn$, $\Delta_\cN$ & orthogonal projections onto $V_k$, $V_\bm$, their increments; $\Delta_\cN = \sum_{\bn \in \cN}\Delta_\bn$ & Sec.~\ref{Preliminaries}\\
$G_\bm$, $\Xi_k$, $\rho_0$ & { Gram matrix, normalized univariate Gram matrix, decay rate of their inverses} & \eqref{E_m}--\eqref{Gram-inverse}\\
$\cM$, $\cM_i$ & maximal function over boxes of side length at most $1$, univariate maximal function in $x_i$ & Sec.~\ref{Preliminaries}\\
\midrule
\multicolumn{3}{l}{\it Nets and quadrature (Section \ref{sec:quad})}\\*
$\cB_\bj$ & elementary boxes of shape $\bj$ & Sec.~\ref{sec:quad}\\
$(t, n, d)$-net, $(t, d')$-sequence & digital net and sequence in base $2$ & Sec.~\ref{sec:quad}\\
$[\bx]_n$ & truncation of the binary digits of $\bx$ after $n$ digits & Sec.~\ref{sec:quad}\\
$(\by_j)_{j \in \NN_0}$, $t_d$ & fixed $(t_d, d - 1)$-sequence & Sec.~\ref{sec:quad}\\
$P^{(i)}_n$ & point set with $\asymp 2^n$ points, $i$th coordinates in $2^{-n}\ZZ$ & \eqref{net-size}\\
$\varphi_B$, $\varphi_D$ & affine maps of $[0,1)^d$ onto a box $B$ and onto a cell $D$ & Sec.~\ref{sec:quad}\\
$D^*(Y)$ & star discrepancy of a point set $Y$ & Sec.~\ref{sec:quad}\\
{ $\partial_u$, $\Pp_m$} & { mixed derivative $\prod_{i \in u}\partial_i$, polynomials of degree $\le m$ in each variable} & { Sec.~\ref{sec:quad}}\\
$I^{(i)}_n$, $L^{(i)}_n$, $\chi_\sigma$ & quasi-Monte Carlo rule on $P^{(i)}_n$, its error, error factor & \eqref{kappa}\\
$\tilde E^{(i)}_{\bm,n}$ & discretized spline projection & Sec.~\ref{sec:quad}\\
\midrule
\multicolumn{3}{l}{\it Littlewood--Paley theory (Section \ref{sec:Lp})}\\*
$\varepsilon^{(i)}$, $\varepsilon_\bn$, $\EE$ & sequences of independent random signs, their products, expectation & Sec.~\ref{sec:Lp}\\
\midrule
\multicolumn{3}{l}{\it Pairs of levels (Sections \ref{sec:Lp} and \ref{sec:algorithm})}\\*
$f_\bk$ & $q_\bk(f) \in V_\bk$ & Sec.~\ref{sec:Lp}\\
{ $\Pi$, $R_\Phi f$} & { pairs $(\bn, \bk)$ with $\bn \le \bk$, $|\bk|_1 > m$; $R_\Phi f = \sum_{(\bn, \bk) \in \Phi}\Delta_\bn f_\bk$} & { \eqref{Pi}}\\
$\tau = (J, I)$, $\kappa$ & Whitney tile of two dyadic sets of levels, tile constant $\kappa = 2d - 1$ & Sec.~\ref{subsec:tiles}\\
{ $H(\tau)$, $j(\tau)$, $l(\tau)$, $c(\tau)$, $l'(\tau)$, $c'(\tau)$} & { length $H(\tau) = 2^{j(\tau)}$; $\min I - 1$, $\max I$, $\min J - 1$, $\max J$} & { Sec.~\ref{subsec:tiles}}\\
$\tau_i$, $c_i$ & tile of $(n_i, k_i)$, $c_i = c(\tau_i)$ & Sec.~\ref{subsec:far}\\
$\Pi_i$, $\Pi_{\rm far}$, $\Pi_{\rm near}$ & far pairs in direction $i$, far pairs, near pairs & Def.~\ref{def:far}\\
\midrule
\multicolumn{3}{l}{\it Blocks (Section \ref{sec:algorithm})}\\*
$\gamma = (S, (\tau_j)_{j \in T})$ & block: strip ($\#S = 1$) or full block ($\#S \ge 2$) & Def.~\ref{def:blocks}\\
$\beta_i$, $\cN_\gamma$, $\cK_\gamma$ & bound on $n_i$; box of projection levels, box of sampling levels & Def.~\ref{def:blocks}\\
{ $\theta_\gamma$, $\Gamma_m$, $\bm_\gamma$} & { sign $(-1)^{\#S + 1}$, set of blocks, rectangle shape} & { Def.~\ref{def:blocks}}\\
{ $s_j$, $i_*(\gamma)$} & { tile exponents, free coordinate for a strip or index of the smallest tile in $S$ for a full block} & { Sec.~\ref{subsec:counting}}\\
{ $u_\gamma$, $u_F$} & { common complexity parameter of a block or family, $\sum_{j\in T\setminus\{i_*(\gamma)\}}s_j$} & { \eqref{block-complexity}}\\
$\mu_\gamma$, $\zeta_\gamma$, $\eta_\gamma$ & multiplicity, over-resolution, { net resolution} & Def.~\ref{def:parameters}\\
$\mathfrak F$, $\mu_F$, $\zeta_F$ & set of families of blocks, parameters of a family & Def.~\ref{def:parameters}\\
\midrule
\multicolumn{3}{l}{\it The algorithm (Section \ref{subsec:filter})}\\*
$Q_\cK$, $g_\gamma$ & filter, part of $f$ with sampling levels in $\cK_\gamma$ above the sparse grid & \eqref{filter}, \eqref{g-gamma-def}\\
{ $Q^{\rm SG}_m$, $\cG_m$, $V^{\rm SG}_m$} & { sparse grid quasi-interpolant, sparse grid, sparse grid spline space} & { Sec.~\ref{subsec:filter}}\\
$i(\gamma)$, $\tilde E_\gamma$ & direction of the net of $\gamma$, discretized projection of $\gamma$ & Sec.~\ref{subsec:filter}\\
{ $X_\gamma$, $\cS_\gamma(\by)$, $X_m$} & { net points of $\gamma$, stencil of a net point, all nodes} & { Sec.~\ref{subsec:filter}}\\
{ $A_m$, $\psi_i$} & { the algorithm, its functions in $A_mf = \sum_if(\by^i)\psi_i$} & { \eqref{algorithm}, \eqref{A_m-sum}}\\
\midrule
\multicolumn{3}{l}{\it Proof of Theorem \ref{thm:main} (Section \ref{sec:proof})}\\*
$\sigma$, $Z$, $Z_\gamma$ & auxiliary exponent, maximal square functions & Sec.~\ref{sec:proof}\\
$\omega_\gamma$, $\omega_F$ & error factor of a block and of a family & \eqref{one-block}\\
\end{longtable}
}

\bibliographystyle{abbrvnat}
\bibliography{sampling-mixed-d}

\end{document}